\documentclass[12pt]{article}
\renewcommand{\baselinestretch}{1.5}
\usepackage[T1]{fontenc}
\usepackage{lmodern}
\usepackage{graphicx,amsmath,amsfonts,amssymb,amsthm,bm}
\usepackage{xcolor}
\usepackage{booktabs,array,tabularx}
\usepackage[round,authoryear]{natbib}
\usepackage{algorithm,algpseudocode}
\usepackage[hidelinks]{hyperref}
\usepackage{microtype}
\graphicspath{{figures/}}
\DeclareMathOperator*{\argmax}{arg\,max}

\newtheorem{theorem}{Theorem}
\newtheorem{proposition}{Proposition}

\newtheorem{assumption}{Assumption}
\theoremstyle{definition}

\newtheorem{remark}{Remark}
\newcommand{\E}{\mathbb E}
\newcommand{\R}{\mathbb R}
\newcommand{\Pp}{\mathbb P}
\newcommand{\cS}{\mathcal S}
\newcommand{\cA}{\mathcal A}

\newcommand{\om}{\omega}
\newcommand{\Om}{\Omega}

\newcommand{\norm}[1]{\left\lVert#1\right\rVert}
\newcommand{\CVaR}{\mathrm{CVaR}}

\title{\vspace{-1.8cm} Omega Ratio Optimization in Markov Decision Processes}
\author{Li Xia\thanks{School of Business, Sun Yat-sen University, Guangzhou, China. Email: \texttt{xiali5@sysu.edu.cn}.}}
\begin{document}
\maketitle

\vspace{-0.5cm}
\begin{abstract}
This paper studies Omega ratio optimization in discrete-time Markov decision processes (MDPs) with finite state and action spaces. The Omega ratio is an important risk measure that compares expected gains with expected losses around a prescribed target. Different from the expectation objective in ordinary MDP theory, the fractional form and positive-part operation of the Omega ratio objective prevent the direct application of the standard Bellman equation and dynamic programming principle. We develop a bilevel optimization method to address this challenge, which includes an outer ratio optimization for a single parameter and an inner policy optimization for MDPs parameterized by the outer ratio. For the outer ratio optimization problem, we prove the monotonicity and convexity of the inner MDP's optimal value function with respect to the ratio parameter, which leads to an iterative root-finding method to find the optimal ratio. For the inner MDP parameterized by a fixed ratio, we construct a standard MDP by augmenting the state space with historical reward information and prove the optimality of history-dependent deterministic policies both for accumulated rewards in finite-horizon and infinite-horizon discounted MDPs. For stationary one-period reward of infinite-horizon MDPs, the inner parametric MDP is transformed into a standard average-reward MDP without state augmentation, where the optimality of stationary deterministic policies is retained. In particular, we propose a centered Bellman optimality equation to treat the unboundedness of the value function and auxiliary state in the discounted case, where a closed-form solution of optimal value function is obtained for the tail part of auxiliary states. Based on the bilevel reformulation, we propose policy iteration type algorithms for solving the Omega ratio MDPs in these three MDP models and error bound guarantees are also established. Numerical experiments, including a stylized inventory management problem, are conducted to verify the effectiveness of our proposed algorithms.
\end{abstract}
\noindent\textbf{Keywords}: Markov decision process; Omega ratio; bilevel optimization; augmented state; risk-sensitive optimization.

\section{Introduction}\label{sec:intro}
The Omega ratio is a reward-risk performance measure that compares the expected upside of a random reward $X$ with its expected downside relative to a prescribed target $\tau$, i.e., $\Omega_\tau(X):= \mathbb E[(X-\tau)^+]/\mathbb E[(\tau-X)^+]$, where $x^+ := \max\{x,0\}$. Introduced by \citet{keating2002}, it is an alternative to the Sharpe ratio and accounts for both the probabilities and the magnitudes of favorable and unfavorable outcomes. Unlike a mean-variance criterion, the Omega ratio uses partial moments around a target and can distinguish distributions with the same first two moments.  It is particularly useful when rewards are asymmetric. The target remains an economically meaningful modeling choice, and optimizing the Omega ratio is significant for risk-sensitive decision making.

The Omega ratio is related to several other performance measures. At a zero target with $\tau=0$, it is a gain-loss ratio based on positive and negative partial moments. At a quantile target such as $\tau=q_\alpha(X)$, it can be expressed using upper and lower tail means, which connects it to the conditional value-at-risk (CVaR) \citep{rockafellar2000} and the Rachev-type reward-risk ratios \citep{biglova2004}. Its relation to expectiles and stochastic ordering is developed by \citet{bellini2018}. These connections concern different descriptions of a reward distribution and indicate that the Omega ratio is a flexible and interpretable risk measure. Thus, the Omega ratio is adopted in not only risk evaluation, but also performance optimization. In static portfolio selection, \citet{kapsos2014} develop a linear programming formulation for Omega ratio maximization. \citet{wagner2019} study portfolio optimization with expectile and Omega functions, and \citet{goel2021} investigate robust Omega optimization using regular vines. The work by \citet{bernard2019} shows that caution is needed when using the Omega ratio in portfolio selection, as the Omega ratio maximizing strategy is found very risky in certain circumstances.
However, the Omega optimization in stochastic dynamic setting is underdeveloped. The major challenge arises from the nonadditivity of the partial moments and the fractional form of objectives, which prevents the direct application of the standard Bellman equation and dynamic programming principle. 

The Markov decision process (MDP) is a fundamental model for sequential decision making under uncertainty \citep{puterman1994}. Classical dynamic programming in MDPs optimizes an expected additive performance objective of rewards through a recursion of value functions on the physical state. Risk-sensitive objectives depend on additional features of the reward distribution and generally require a different formulation and technique beyond dynamic programming. Exponential utility of rewards leads to multiplicative dynamic programming \citep{howard1972}, which is also the seminal work of risk-sensitive optimization in the regime of MDPs. For variance-related criteria, \citet{sobel1982} conducts the pioneering work in variance optimization of MDPs and he investigates this problem by reformulating as mathematical programming using steady-state occupancy measures for undiscounted MDPs \citep{sobel1994}. The computational difficulties are investigated by \citet{mannor2013} and NP-hardness is analyzed for mean-variance optimization of accumulated rewards in finite-horizon MDPs. \citet{xia2016} develops a pseudo-variance formulation for stationary variance optimization in MDPs and derives a difference formula and a policy iteration method. 
This approach is then extended to the combined mean and variance criterion in average MDPs, and \citet{xiaMa2026} further develop global algorithms for stationary mean-variance MDPs by iteratively adopting policy dominance, similar to the form of branch and bound in mathematical programming. For the mean-variance optimization of accumulated rewards in finite-horizon MDPs, \cite{Schlosser2025mean} develop an approximation method based on distorted variance, which constructs a sequence of tractable auxiliary problems within a prescribed optimality gap.

Other risk-sensitive criteria illustrate the role of suitable auxiliary variables and state augmentation. For CVaR of accumulated costs, \citet{bauerleOtt2011} develop an MDP formulation with an augmented state space, which motivates the following investigation on CVaR MDPs in the literature \citep{haskell2015,huang2016,miller2017}.  
\citet{xiaGlynn2022} study the long-run CVaR minimization in stationary MDPs and develop a bilevel optimization transformation, where a policy iteration type method is proposed for local convergence and a sensitivity-analysis method for computing break points is developed for global convergence, respectively. A recent work for long-run CVaR maximization in MDPs is also developed by \cite{Xia2026b}, where the results of risk-seeking present a different structure from risk-averse CVaR minimization, including the unsufficiency of deterministic policies and the saddle-point solution for optimization. For VaR or quantile in MDPs, this criterion is nonconvex and noncoherent, which is much more difficult to optimize. \citet{Li2022} is the first work with effective algorithm for solving VaR MDPs, where they develop a sophisticated technique to decompose the VaR of the aggregated random variables into a max-min optimization problem. By leveraging the VaR's translation invariance and the state-augmentation approach, they propose a value iteration type algorithm. 
With a different approach, \citet{xiaPan2025} develop a bilevel reformulation for VaR MDPs where the outer is an auxiliary quantile target and the inner is a probabilistic MDP with a confidence constraint. This bilevel MDP formulation is intuitive and motivates the development of policy iteration type algorithms for solving both finite-horizon and infinite-horizon MDPs with VaR criteria. 
Importantly, \citet{bauerleRieder2014} study a more general utility criteria for MDPs, where a certainty equivalent of the total or discounted cost over a finite and an infinite horizon MDP is considered. It contains the classical exponential utility as a special case, and an ordinary MDP with extended state space and value iteration algorithms are proposed to solve the problem under certain conditions.
Moreover, there exists a rich body of literature that develops an alternative approach by constructing time-consistent dynamic risk measures with nested conditional risk mappings \citep{ruszczynski2006conditional,ruszczynski2010}. Such a nested criterion is generally different from applying one static risk functional to the total reward at the initial time, but naturally leads to a dynamic programming principle. For a comprehensive review of risk-sensitive MDPs, readers can refer to a recent survey by \citet{bauerle2024} and the references therein.

The literature on ratio objectives in MDPs is sparse.
In the setting of dynamic portfolio optimization, \citet{kovacova2022} develop acceptability maximization for coherent acceptability indices and study the dynamic optimization of gain-to-loss ratio (a special case of the Omega ratio with $\tau=0$) by using a so-called set-valued Bellman principle \citep{kovacova2021}. 
Ratio objectives have also been considered in the society of reinforcement learning. \citet{suttle2021} study cost-aware ratio optimization of reinforcement learning that aims to maximize the ratio of long-run average reward to long-run average cost. In particular, \citet{suttle2022} investigate policy gradient methods for ratio optimization and include an Omega ratio criterion based on stationary state-action occupation measures. Their formulation already covers stationary partial-moment ratios, but they use policy gradients to conduct optimization, which essentially differs from dynamic programming in efficiency and mathematical rigors.  More recently, \citet{ma2025} develop a trilevel optimization framework for Sharpe ratio in MDPs. This line of research motivates the separation of the fractional and nonadditive components of the Omega ratio criterion. Nevertheless, the ratio related to accumulated rewards of MDPs is not considered in these papers. 
To the best of our knowledge, there exists no literature on dynamic programming-based Omega ratio optimization in varied MDP settings, especially the Omega ratio of both accumulated and stationary rewards. 
In the present paper, our focus is an exact dynamic programming formulation for the {Omega ratio of accumulated rewards} in finite-horizon, its discounted infinite-horizon extension, and a unified comparison with the Omega ratio criterion of stationary one-period rewards. The distinction between accumulated and stationary rewards is essential: the positive part of a sum does not equal the sum of positive parts.

Two difficulties arise in accumulated-reward Omega optimization. First, the numerator and denominator must be optimized jointly, which induces a fractional objective in MDPs. Second, after a fractional transformation, the expected positive and negative parts of the total reward remain nonadditive on the original state space. We address the first difficulty by a scalar parameter of ratio, following fractional programming \citep{dinkelbach1967}. We address the second by recording the accumulated reward up to now as an auxiliary state variable. We transform the original Omega ratio MDP into a bilevel optimization reformulation, where the outer is the scalar ratio parameter optimization and the inner is the policy optimization of parametric MDPs with ratio parameter. 
Fixing the scalar parameter of ratio at the outer level then gives an ordinary expected-utility MDP problem on an augmented state space at the inner level. We further show that the optimal value function of the inner parametric MDPs is monotonely decreasing with respect to the ratio parameter and the optimal Omega ratio is exactly the unique zero-root of this monotone function. In this sense, our proposed method presents a bilevel optimization procedure, with a scalar root-finding problem at the outer level and policy optimization at the inner level of parametric MDPs. To handle the challenge caused by the unboundedness of value function and auxiliary states in the case of infinite-horizon discounted MDPs, we propose a centered Bellman optimality equation to restrict the value function to a bounded range and obtain a closed-form solution of the optimal value function for the tail part of auxiliary states. The optimality of history-dependent deterministic policies is established for the accumulated rewards in both finite-horizon and infinite-horizon discounted cases, while the optimality of stationary deterministic policies is retained for the one-period rewards in stationary MDP case. Based on the bilevel reformulation, we propose policy iteration type algorithms to iteratively find the optimum in three different criteria of Omega ratio in MDPs. The error bound analysis is also established when $\epsilon$-optimal policy is desired. Finally, we conduct numerical experiments with a toy example and a stylized inventory management problem to verify the effectiveness of our proposed algorithms. The necessity of history-dependent policies for optimality is also demonstrated in numerical examples.

The main contributions of this paper are three-fold.
First, we propose a bilevel reformulation for Omega ratio MDPs, which provides an efficient optimization procedure with a finitely terminating ratio iteration. To the best of our knowledge, our work is the first to study the Omega ratio optimization in varied MDP settings and with dynamic programming construction for both accumulated and stationary rewards. Second, we establish the structure properties of this optimization problem, including the monotonicity and convexity of the inner parametric MDP's optimal value function and the root-finding equivalence of optimal Omega ratio. The necessity of history reward information is also derived for optimal policies in the accumulated-reward Omega ratio MDPs.
Third, we develop policy iteration type algorithms for solving Omega ratio MDPs in three different criteria, including finite-horizon accumulated rewards, infinite-horizon discounted rewards, and stationary one-period rewards. We also provide a technique of centered Bellman optimality equation for treating the unboundedness of value functions in infinite-horizon discounted MDPs, which is inspiring for solving unbounded MDPs.

The remainder of the paper is organized as follows. Section~\ref{sec:model} introduces the definition of Omega ratio and formulates the Omega ratio MDPs in three different criteria. Section~\ref{sec:framework} presents a general optimization framework for Omega ratio MDPs, where the bilevel reformulation and optimality structures are proposed. Section~\ref{sec:finite} investigates the Omega ratio optimization in finite-horizon MDPs.  Section~\ref{sec:infinite} discusses the cases of infinite-horizon MDPs with discounted rewards and stationary one-period rewards, respectively. Section~\ref{sec:numerical} conducts the numerical experiments and Section~\ref{sec:conclusion} concludes the paper.

\section{Problem Formulation}\label{sec:model}
\subsection{Omega ratio and related measures}
For any $x\in\R$, write $x^+=\max\{x,0\}$ and $x^-=\max\{-x,0\}$. Let $X$ be an integrable random variable and $\tau\in\R$ a target. We define
\begin{equation}\label{eq:return-risk}
 N_\tau(X):=\E[(X-\tau)^+],\qquad
 D_\tau(X):=\E[(X-\tau)^-]=\E[(\tau-X)^+].
\end{equation}
The upside potential $N_\tau(X)$ and the downside risk $D_\tau(X)$ are both \emph{partial moments} of $X$ around the target $\tau$. Let $F_X$ denote the distribution function of $X$. We have
\begin{equation*}\label{eq:omega_integrals}
 N_\tau(X)=\int_\tau^\infty[1-F_X(x)]\,dx,\qquad
 D_\tau(X)=\int_{-\infty}^\tau F_X(x)\,dx.
\end{equation*}
These formulas remain valid for both continuous and discrete random variables.

Proposed by \citet{keating2002}, the \emph{Omega ratio} is defined as the ratio of $N_\tau(X)$ and $D_\tau(X)$ in \eqref{eq:return-risk}, i.e.,
\begin{equation}\label{eq:omega}
 \Om_\tau(X):=\frac{N_\tau(X)}{D_\tau(X)},
\end{equation}
where $\Om_\tau(X)$ is called the Omega ratio of random reward $X$ at target $\tau$.
Unless specified otherwise, the denominator is positive. If $D_\tau(X)=0<N_\tau(X)$, the ratio has extended value $+\infty$. 
The Omega ratio $\Om_\tau(X)$ is a relative measure of the expected gain to the expected loss around the target $\tau$. It is nonincreasing in $\tau$ wherever it is finite, since its numerator is nonincreasing and its denominator is nondecreasing.

As the identity $X - \tau = (X-\tau)^+ - (\tau-X)^+$, we have $\E(X) - \tau = \E[(X-\tau)^+] - \E[(\tau-X)^+]$ and \eqref{eq:omega} can be rewritten as
\begin{equation}\label{eq:mean_identity} 
 \Om_\tau(X)=1+\frac{\E(X)-\tau}{D_\tau(X)}.
\end{equation}
The last term $\frac{\E(X)-\tau}{D_\tau(X)}$ in \eqref{eq:mean_identity} is called the \emph{Sharpe Omega ratio} \citep{kazemi2004}, which measures the ratio of the mean deviation from the target to the downside risk. Therefore, similar to the widely used metric of the \emph{Sharpe ratio} that measures the mean excess return to the standard deviation, the Omega ratio is a relative measure of the mean excess return to the downside risk $D_\tau(X)$. If $\tau<\E(X)$, then $N_\tau(X)>D_\tau(X)$ and $\Om_\tau(X)>1$. Conversely, if $\tau>\E(X)$, then $\Om_\tau(X)<1$. If $\tau=\E(X)$, then $\Om_\tau(X)=1$.
Moreover, for $a>0$ and $c\in\R$, we have $\Om_{a\tau+c}(aX+c)=\Om_\tau(X)$, which indicates that the Omega ratio is invariant under positive scaling and translation of the random variable and the target.

To make the tail interpretation precise, suppose $X$ has a continuous distribution and $\tau$ equals the $\alpha$-quantile of $X$, i.e., $\tau=q_\alpha$ satisfies $\Pp(X\leq q_\alpha)=\alpha\in(0,1)$. Let
\[
 L_\alpha :=\E[X | X \leq q_\alpha],\qquad
 U_\alpha :=\E[X | X \geq q_\alpha].
\]
Then we know that $L_\alpha$ and $U_\alpha$ are the left-tail and right-tail CVaR at confidence level $\alpha$, respectively. We can further rewrite \eqref{eq:omega} as
\begin{equation}\label{eq:tail_relation}
 \Om_{q_\alpha}(X)=\frac{1-\alpha}{\alpha}
       \frac{U_\alpha-q_\alpha}{q_\alpha-L_\alpha}.
\end{equation}
Equation~\eqref{eq:tail_relation} shows that the Omega ratio can also be interpreted as a ratio of \emph{centered} tail means with adjusted weight. Another risk measure called the \emph{Rachev ratio} \citep{biglova2004} is defined as the ratio of the right-tail mean to the left-tail mean, i.e.,
\[
 R_\alpha(X) := \frac{\CVaR_{1-\alpha}(X)}{\CVaR_{\alpha}(-X)} =  -\frac{U_{1-\alpha}}{L_\alpha}.
\]
It has a connection to the Omega ratio in \eqref{eq:tail_relation}, especially when the target $\tau$ is a quantile with $\alpha=0.5$. 

The Omega ratio is also related to the \emph{expectile}. For square-integrable $X$, the expectile $e_\alpha$ of $X$ at level $\alpha \in (0,1)$ is defined as \citep{bellini2014}
\[
 e_\alpha(X) := \arg\min_{\xi \in \R} \left\{ \alpha \E\!\left[((X-\xi)^+)^2\right] + (1-\alpha) \E\!\left[((X-\xi)^-)^2\right] \right\}.
\]
Its first-order condition indicates that $e_\alpha$ should satisfy $\alpha \E(X-e_\alpha)^+ = (1-\alpha)\E(e_\alpha-X)^+$. Consequently, we have the following relation between the expectile and the Omega ratio
\begin{equation}\label{eq:expectile}
 \tau = e_\alpha(X)\quad\Longleftrightarrow\quad
 \Om_\tau(X)=\frac{1-\alpha}{\alpha}.
\end{equation}
Equation \eqref{eq:expectile} is consistent with the results in \citet{bellini2018}, which shows that these two metrics have a one-to-one relation. 
More specifically, when $\tau = 0$, we have $\Om_0(X) = \frac{\E(X^+)}{\E(X^-)}$, which is also called the \emph{gain-loss ratio} in finance. 

In summary, the Omega ratio is an important and useful risk measure in finance and economics. It has connections to other risk measures such as CVaR, Rachev ratio, and expectiles. In this paper, we focus on the optimization of the Omega ratio in MDPs, which presents unique challenges due to its fractional form and nonadditive nature.

\subsection{Omega ratio MDPs}
Consider a discrete-time MDP with \emph{finite} state space $\cS$ and action space $\cA$. After action $A_t$ is selected in state $S_t$ at time $t \in \mathcal T=\{0,1,\dots\}$, the next state $S_{t+1}$ and realized reward $R_t$ are drawn from a finite-support joint kernel
\begin{equation}\label{eq:kernel}
 K_t(s',r| s,a)=\Pp(S_{t+1}=s',R_t=r| S_t=s,A_t=a), \quad s,s' \in \cS,~ a \in \cA,~ r \in \mathcal R,
\end{equation}
where $\mathcal R$ is the \emph{finite} support of the one-step reward. This joint kernel formulation accommodates stochastic rewards and allows arbitrary conditional dependence between the one-step reward and the next state \citep{chung1987discounted}, which is more general than the standard MDP formulation with deterministic rewards. In particular, deterministic state-action rewards and transition-dependent deterministic rewards are special cases of this model.
With this joint kernel, we have the state transition probability matrix $\bm P_t$ of this MDP at time $t$
\begin{equation*}
  P_t(s'|s,a)=\Pp(S_{t+1}=s'| S_t=s,A_t=a)=\sum_{r
  \in \mathcal R} K_t(s',r| s,a)
\end{equation*}
and its one-step expected reward function
\begin{equation*}
 r_t(s,a)=\E(R_t| S_t=s,A_t=a)=\sum_{s',r} r K_t(s',r| s,a).
\end{equation*}
The joint kernel formulation is particularly useful for risk related criteria rather than the expectation criterion in standard MDPs, since it allows for a stochastic one-step reward $R_t$ that may depend on the next state $S_{t+1}$. Note that this formulation is similar to the model in stochastic control with $S_{t+1}=f(S_t,A_t,\xi_t)$ and $R_t=g(S_t,A_t,\xi_t)$,
where $f$ and $g$ are measurable functions and $\xi_t$ is a sequence of independent exogenous random variables. These two formulations can generate the same conditional joint laws and are equivalent in distribution.
Such formulation is useful in applications such as inventory control and revenue management, where the one-step reward depends on the realized demand or sales, and in this case, we have 
\begin{equation*}
  \mathbb P(R_t=r|S_{t+1}=s',A_t=a,S_t=s) = \frac{K_t(s',r|s,a)}{P_t(s'|s,a)} = \frac{K_t(s',r|s,a)}{\sum_{r'} K_t(s',r'|s,a)}.
\end{equation*}
For infinite-horizon MDP models, we usually assume the system model is time-homogeneous and omit the subscript $t$ for the transition kernels. The initial state $S_0$ has a prescribed distribution $\mu \in \mathcal P(\cS)$ if it is not determined prior to the start of the process.

A policy $d = (d_0,d_1,\cdots)$ specifies a series of decision rules $d_t$ which may be randomized and dependent on the observed history
\[
 H_t=(S_0,A_0,R_0,S_1,\ldots,A_{t-1},R_{t-1},S_t).
\]
That is, we have $d_t(a|H_t) \in \mathcal P(\cA)$ with $a \in \cA$ and $H_t \in \mathcal H_t$, where $\mathcal H_t := \cS \times \cA \times \mathcal R \cdots \times \cS$ is the space of history up to time $t$. When $d_t(a|H_t) \equiv d_t(a|S_t)$ for any $H_t$, we call $d_t$ Markovian. When $d_t(a|s)$ is a Dirac distribution at a specific action, we call $d_t$ deterministic and further denote its deterministic action as $d_t(s) \in \mathcal A$. When $d_t$ is independent of $t$, we call it stationary.
Let $\mathcal D^{\rm HR},~ \mathcal D^{\rm MR},~ \mathcal D^{\rm HD},~ \mathcal D^{\rm MD}$, $\mathcal D^{\rm SR}$, and $\mathcal D^{\rm SD}$ be the class of history-dependent randomized, Markovian randomized, history-dependent deterministic, Markovian deterministic, stationary randomized, and stationary deterministic policy space, respectively.

For a finite-horizon MDP with terminal stage $T$, and an infinite-horizon MDP with a discount factor $\gamma \in(0,1)$, respectively, define the accumulated and discounted rewards
\begin{equation}\label{eq:returns}
 G_{0:T}^{d,s_0} := \sum_{t=0}^{T}R_t,\qquad
 G_{\gamma,\infty}^{d,s_0} := \sum_{t=0}^{\infty}\gamma^tR_t,
\end{equation}
where we always assume the terminal reward $R_T\equiv 0$ without loss of generality.
Both $G_{0:T}^{d,s_0}$ and $G_{\gamma,\infty}^{d,s_0}$ are random variables under the law induced by the policy $d$ and the initial state~$s_0$. Therefore, we can apply the Omega ratio definition \eqref{eq:omega} to each of them. Accordingly, the Omega ratio optimization for finite and infinite horizon MDPs are defined as follows, respectively.
\begin{equation}\label{eq:cumulative_problems}
 \om_T^*=\sup_{d \in \mathcal D^{\rm HR}}\Om_\tau(G_{0:T}^{d,s_0}),\qquad \om_\gamma^*=\sup_{d \in \mathcal D^{\rm HR}}\Om_\tau(G_{\gamma,\infty}^{d,s_0}).
\end{equation}

For the third criterion of infinite-horizon MDPs with steady-state behaviors, let $d(a|s)$ be a stationary randomized policy. Let $\bm P^d$ be its state transition probability matrix, and suppose it has a unique invariant distribution $\bm \pi^d$ which is a row vector with element $\pi^d(s)$ for the stationary distribution of each state $s$. It is well known that $\bm \pi^d$ satisfies the linear equations $\bm \pi^d = \bm \pi^d \bm P^d$ and $\bm \pi^d \bm 1 = 1$, where $\bm 1$ is a column vector of all ones. In this criterion, we focus on the one-step reward when the system reaches steady, which can also be interpreted as a random variable as follows. Define a stationary one-period reward $G_{\mathrm{st}}^d$ as a random variable whose support is $\{r : r \in \mathcal R\}$ and the associated distribution is determined by
\begin{equation}\label{eq:stationary_law}
 \Pp(G_{\mathrm{st}}^d=r)=
 \sum_{s,a,s'}\pi^d(s)d(a|s)K(s',r|s,a), \qquad r \in \mathcal R.
\end{equation}
Therefore, the Omega ratio optimization for stationary (steady-state) rewards in infinite-horizon MDPs is defined as follows.
\begin{equation}\label{eq:stationary_problem}
 \om_{\mathrm{st}}^*=\sup_{d \in \mathcal D^{\rm HR}}\Om_\tau(G_{\mathrm{st}}^d),
\end{equation}
where $G_{\mathrm{st}}^d$ is independent of initial state since the system is in a steady state. The stationary one-period reward $G_{\mathrm{st}}^d$ is a random variable that depends on the stationary distribution $\bm \pi^d$ which is induced by policy $d$. Its Omega ratio optimization is a stochastic dynamic optimization problem since policy $d$ will determine the system dynamic behaviors that further determine the Omega ratio.

\begin{remark}
The three criteria of Omega ratio optimization in \eqref{eq:cumulative_problems} and \eqref{eq:stationary_problem} do not fit the standard model of MDPs, which requires the objective to be an additive expected form, so that the associated Bellman equation admits a recursive decomposition. The fractional form and positive-part operation of the Omega ratio objective do not have recursive structure, which prevents the direct application of the standard Bellman equation and dynamic programming principle. Therefore, we need to develop a new method to solve these problems.
\end{remark}

In order to investigate the three Omega ratio MDPs in \eqref{eq:cumulative_problems} and \eqref{eq:stationary_problem}, we first impose the following assumption on the denominator and numerator of the Omega ratio objective, which will be used in the convergence and error analysis of our proposed method.

\begin{assumption}\label{ass:denominator}
The denominator and numerator of the Omega ratio objective are bounded, i.e., there are constants $b,B,A$ such that
\begin{equation}\label{eq:denominator_bounds}
 0<b\leq D_\tau(G^d)\leq B<\infty,\qquad 0\leq N_{\tau}(G^d)\leq A <\infty
 \qquad \forall d \in \mathcal D,
\end{equation}
where $G^d$ is an abbreviated notation representing the random return such as $G_{0:T}^{d,s_0}$, $G_{\gamma,\infty}^{d,s_0}$, or $G_{\rm st}^d$.
\end{assumption}

Assumption~\ref{ass:denominator} is easy to satisfy in practice. Actually, its bounds $b, B, A$ can be attained by solving associated MDPs with minimization or maximization. With these constants in hand, we can derive that the Omega ratio objective is bounded by $A/b$, i.e.,
\begin{equation}\label{eq:omega_bounds}
 0 \leq \Om_\tau(G^d)\leq \frac{A}{b} , \qquad \forall d \in \mathcal D.
\end{equation}
If a policy can attain the $\sup$ value in \eqref{eq:cumulative_problems} or \eqref{eq:stationary_problem}, we call it an \emph{Omega optimal policy} $d^*$ and the $\sup$ operator can be replaced by $\max$. Otherwise, we define an Omega $\epsilon$-optimal policy $d^*_{\epsilon}$ that attains a value within $\epsilon$ of the $\sup$ value, i.e., 
\begin{equation}\label{eq:epsilon_optimal}
\Om_\tau(G^{d^*_{\epsilon}})\geq \sup_{d \in \mathcal D}\Om_\tau(G^d)-\epsilon, \qquad \epsilon \geq 0. 
\end{equation}
Of course, when $\epsilon=0$, an Omega $\epsilon$-optimal policy is reduced to an Omega optimal policy.

In the following sections, we will develop a bilevel optimization method to solve these Omega ratio MDP problems \eqref{eq:cumulative_problems} and \eqref{eq:stationary_problem}, which combines an outer ratio iteration with an inner policy optimization for MDPs parameterized by the outer ratio.

\section{General Framework for Omega Ratio MDPs}\label{sec:framework}
In this section, we will develop a general optimization framework for Omega ratio, which works in various settings of MDPs.
We first handle the challenge caused by the fractional form of the Omega ratio objective. The following result shows that the Omega ratio optimization can be reformulated as a parametric linear combination of the numerator and denominator, which is a technique adopted in fractional programming \citep{dinkelbach1967}. 

For the ratio optimization, we define a \emph{piecewise-linear utility function} as follows.
\begin{equation}\label{eq:utility}
 u_\om(x)=x^+-\om x^-=\begin{cases}x,&x\geq0,\\ \om x,&x<0,\end{cases}
 \qquad \om \in \mathbb R^+.
\end{equation}
This utility function $u_\om(\cdot)$ aims to penalize the negative part of the return with a scalar weight $\om$. It is nondecreasing and has Lipschitz constant $L_\om := \max\{1, \om\}$. It is concave when $\om\geq1$ and convex when $0\leq\om\leq1$. When $\om=1$, $u_\om(x) = x$ degenerates to the identity function. $u_\om(\cdot)$ is also \emph{positively homogeneous}, i.e., $u_\om(\lambda x) = \lambda u_\om(x)$ for any $\lambda \geq 0$. These properties of $u_\om(\cdot)$ are useful in the later analysis.

With the utility function $u_\om(\cdot)$, we define the optimal value function of a \emph{parametric MDP} aiming to maximize the \emph{expected utility} of the return minus the target $\tau$ as follows.
\begin{equation}\label{eq:F}
 F^*(\om) := \sup_{d\in\mathcal D}\E [u_\om(G^d-\tau)] = \sup_{d \in \mathcal D}\{N_\tau(G^d)-\om D_\tau(G^d)\},  \qquad \om \in \mathbb R^+, 
\end{equation}
where $G^d$ represents the random return of the MDP under policy $d$ (its initial state is $s_0$ and omitted by default), i.e., $G^d$ can be interpreted as $G_{0:T}^{d,s_0}$, $G_{\gamma,\infty}^{d,s_0}$, or $G_{\rm st}^{d}$ in \eqref{eq:returns} or \eqref{eq:stationary_law}. If the $\sup$ is attainable, we denote the associated optimal policy by $d^*(\om)$, i.e.,
\begin{equation}
  d^*(\om) \in \argmax_{d\in\mathcal D}\mathbb E[u_\om(G^d-\tau)] = \argmax_{d\in\mathcal D}\{N_\tau(G^d)-\om D_\tau(G^d)\}, \qquad \om \in \mathbb R^+.
\end{equation}
The following result shows that the optimal value function $F^*(\om)$ is a \emph{convex} and \emph{strictly decreasing} function of the ratio parameter $\om$ and has a unique zero, which exactly is the optimal Omega ratio $\om^*$ in \eqref{eq:cumulative_problems} or \eqref{eq:stationary_problem}.

\begin{theorem}[Properties of $F^*(\om)$]\label{thm:root}
Under Assumption~\ref{ass:denominator}, let $\om^*=\sup_d N_\tau(G^d)/D_\tau(G^d)$. The optimal value function $F^*(\om)$ in \eqref{eq:F} has the following properties.
\begin{enumerate}
\item[(a)](Convexity and Monotonicity) $F^*(\om)$ is convex, continuous, and strictly decreasing in $\om$.
\item[(b)](Boundness) For any $\om_2>\om_1\geq0$, the difference of their optimal values is bounded by
\begin{equation}\label{eq:slopebounds}
 -B(\om_2-\om_1)\leq F^*(\om_2)-F^*(\om_1)
             \leq-b(\om_2-\om_1).
\end{equation}
\item[(c)](Root optimality) The optimal Omega ratio $\omega^*$ of MDPs \eqref{eq:cumulative_problems} or \eqref{eq:stationary_problem} is the unique zero of $F^*(\cdot)$, i.e., $F^*(\om^*)=0$. 
\end{enumerate}
\end{theorem}
\begin{proof}
  We first prove (b). For any $\om_2>\om_1 \geq 0$, we have
\begin{eqnarray*}
 F^*(\om_2)-F^*(\om_1)
 &=& \sup_d\{N_\tau(G^d)-\om_2D_\tau(G^d)\}-\sup_d\{N_\tau(G^d)-\om_1D_\tau(G^d)\} \\
 &\leq& \sup_d\{N_\tau(G^d)-\om_2D_\tau(G^d)-N_\tau(G^d)+\om_1D_\tau(G^d)\} \\
 &=& -(\om_2-\om_1)\inf_d D_\tau(G^d) \leq -b(\om_2-\om_1).
\end{eqnarray*}
Similarly, we have
\begin{eqnarray*}
 F^*(\om_2)-F^*(\om_1)
 &=& \sup_d\{N_\tau(G^d)-\om_2D_\tau(G^d)\}-\sup_d\{N_\tau(G^d)-\om_1D_\tau(G^d)\} \\
 &=& \inf_d\{-N_\tau(G^d)+\om_1D_\tau(G^d)\} - \inf_d \{-N_\tau(G^d)+\om_2D_\tau(G^d)\} \\
 &\geq& \inf_d\{-N_\tau(G^d)+\om_1D_\tau(G^d)+N_\tau(G^d)-\om_2D_\tau(G^d)\} \\
 &=& -(\om_2-\om_1)\sup_d D_\tau(G^d) \geq -B(\om_2-\om_1).
\end{eqnarray*}

Second, we prove (a). For each policy $d$, $N_\tau(G^d)-\om D_\tau(G^d)$ is affine in $\om$, so its supremum $F^*(\om)$ is convex in $\om$. From \eqref{eq:slopebounds}, taking $\om_2 \to \om_1$, we have $F^*(\om_2) \to F^*(\om_1)$, which proves the continuity of $F^*(\om)$. The strictly decreasing nature follows from the bounds in \eqref{eq:slopebounds}. 

Third, we prove (c). Since $F^*(0)=\sup_d N_\tau(G^d)\geq0$, we have $F^*(0) \leq A$. Substituting $\om_1=0$ and $\om_2=A/b$ into \eqref{eq:slopebounds}, we can derive $F^*(A/b)\leq A-(A/b)b = 0$. Thus, the intermediate value theorem implies that there exists $\om^*\in[0,A/b]$ such that $F^*(\om^*)=0$. The uniqueness of $\om^*$ follows from the strictly decreasing property of $F^*(\om)$. For the zero root $\omega^*$, we have $F^*(\om^*) = \sup_{d \in \mathcal D}\{N_\tau(G^d)-\om^* D_\tau(G^d)\} = 0$, which implies that for any policy $d$, we have $N_\tau(G^d)-\om^* D_\tau(G^d) \leq 0$. Both sides can be divided by $D_\tau(G^d) >0$, which gives $N_\tau(G^d)/D_\tau(G^d) \leq \om^*$. Thus, it is easy to verify that $\om^* = \sup_d N_\tau(G^d)/D_\tau(G^d)$ is the optimal Omega ratio of MDPs.
\end{proof}

From Theorem~\ref{thm:root}, we can see that $F^*(\om)$ is a fundamental function in the Omega ratio MDPs. With the boundedness property \eqref{eq:slopebounds}, we can directly have the following result.
\begin{equation*}
  b|\om^*-\om|\leq|F^*(\om)|\leq B|\om^*-\om|, \qquad \forall \om \in \mathbb R^+.
\end{equation*}
The optimal Omega ratio $\om^*$ is the unique root of  $F^*(\om)$ in \eqref{eq:F}. With the decreasing monotonicity of $F^*(\om)$, we can directly have 
\begin{equation*}
  F^*(\om)>0  \iff  \om<\om^*;\qquad
  F^*(\om)<0  \iff  \om>\om^*.
\end{equation*}
Therefore, we can solve the Omega ratio MDPs by decomposing the original problem into a \emph{bilevel optimization problem}: the outer problem is to find the root of $F^*(\om)$, and the inner problem is to solve the parametric MDP in \eqref{eq:F} to obtain $F^*(\om)$. The following theorem presents such bilevel reformulation and shows a \emph{necessary and sufficient condition} of an Omega-optimal policy.

\begin{theorem}[Bilevel optimization reformulation]\label{thm:bilevel_reformulation}
The Omega ratio MDP in \eqref{eq:cumulative_problems} and \eqref{eq:stationary_problem} can be reformulated as a bilevel optimization problem
\begin{equation}\label{eq:bilevel}
 \om^* = \sup_{d \in \mathcal D} \frac{N_\tau(G^d)}{D_\tau(G^d)} \iff \max\left\{\om \geq 0: \sup_{d\in\mathcal D}\mathbb E[u_\om(G^d-\tau)] \geq 0 \right\}.
\end{equation}
A policy $d^*$ is Omega optimal if and only if it attains the inner parametric MDP $F^*(\om^*)$ in \eqref{eq:F}, i.e.,
\begin{equation}\label{eq:inner_optimality}
 d^* \in \argmax_{d\in\mathcal D}\mathbb E[u_{\om^*}(G^d-\tau)] = \argmax_{d\in\mathcal D}\left\{N_\tau(G^d)-\om^*D_\tau(G^d)\right\}.
\end{equation}
\end{theorem}

The proof of Theorem~\ref{thm:bilevel_reformulation} is straightforward from the proof of Theorem~\ref{thm:root} and we omit it for brevity. It is easy to see that we can rewrite \eqref{eq:bilevel} from another direction and derive a different form of bilevel optimization reformulation as follows.
\begin{equation}\label{eq:bilevel2}
 \om^* = \sup_{d \in \mathcal D} \frac{N_\tau(G^d)}{D_\tau(G^d)} \iff \min\left\{\om \geq 0:  \sup_{d\in\mathcal D}\mathbb E[u_\om(G^d-\tau)] \leq 0 \right\}.
\end{equation}

\begin{remark}
  The bilevel reformulation in \eqref{eq:bilevel} or \eqref{eq:bilevel2} provides an alternative perspective on the Omega ratio MDP, emphasizing the maximization (minimization) of the ratio parameter $\om$ subject to the \emph{constraint} that the optimal value of the inner parametric MDP is non-negative (non-positive). Interestingly, such a bilevel reformulation for risk-sensitive MDPs also exists for other risk optimization in MDPs, such as variance \citep{xia2016}, CVaR\citep{xiaGlynn2022}, and VaR \citep{xiaPan2025}. Especially, for VaR minimization with $\alpha$-confidence in MDPs, the bilevel reformulation is \citep{xiaPan2025} 
  \begin{equation*}
    {\rm VaR}^*_\alpha = \inf_{d \in \mathcal D} \min\{\lambda: \mathbb P(G^d \leq \lambda) \geq \alpha\} \iff \min\{\lambda: \sup_{d\in\mathcal D}\Pp(G^d \leq \lambda) \geq \alpha\},
  \end{equation*}
  which has similarity to our \eqref{eq:bilevel} or \eqref{eq:bilevel2} and both have constraints in inner parametric MDPs. These observations suggest that the bilevel reformulation may exhibit as a common pattern for a large class of risk-sensitive MDPs.
\end{remark}

Theorem~\ref{thm:bilevel_reformulation} shows that the Omega ratio MDP can be equivalently solved by the bilevel optimization problem, and the Omega optimal policy can be obtained by solving the inner parametric MDP with $\om^*$. 
Below, we derive an efficient method to iteratively find the root of $F^*(\om)$ in \eqref{eq:F} and further obtain the Omega optimal policy $d^*$. Note that the valid domain of Omega ratios of MDPs is $\om \in [0, A/b]$ based on \eqref{eq:omega_bounds}.

\begin{theorem}[Ratio iteration method]\label{thm:dinkelbach}
Suppose Assumption~\ref{ass:denominator} holds and every inner problem encountered has an optimizer. Initialize $\om_0=0$ and generate a sequence $\{\om_0,\om_1,\dots,\om_k,\dots\}$ by choosing
\begin{equation}\label{eq:dinkelbach}
 d_k \in \argmax_{d \in \mathcal D}\{N_\tau(G^d)-\om_kD_\tau(G^d)\}, \qquad 
 \om_{k+1}=\frac{N_\tau(G^{d_k})}{D_\tau(G^{d_k})}=\om_k + \frac{F^*(\om_k)}{D_\tau(G^{d_k})}.
\end{equation}
\begin{enumerate}
  \item[(a)] (Convergence) The sequence $\{\om_k\}$ is strictly increasing and converges to $\om^*$ with a linear rate
  \begin{equation}\label{eq:rate}
    0 \leq \om^*-\om_{k+1} \leq \left(1-\frac bB\right)(\om^*-\om_k).
  \end{equation}
  \item[(b)] (Finite termination) If all inner optimizers can be chosen from a finite set of policies, the iteration terminates after finitely many exact solves. If the iteration terminates with a condition $F^*(\om_{k+1}) \leq b \epsilon$, the selected policy $d_k$ in \eqref{eq:dinkelbach} is Omega $\epsilon$-optimal, i.e.,
  \begin{equation}\label{eq:finite_stop}
    \Om_\tau(G^{d_k}) \geq \om^* - \epsilon.
  \end{equation}
\end{enumerate}
\end{theorem}
\begin{proof}
  First, we prove (a). The sequence $\{\om_k\}$ is well-defined since the inner optimization problem has an optimizer.
Since numerators are nonnegative, $\om_0 \leq \om^*$. If $\om_k \leq \om^*$, then
\begin{equation}\label{eq:increment}
 \om_{k+1}-\om_k = \frac{F^*(\om_k)}{D_\tau(G^{d^*(\om_k)})} \geq 0.
\end{equation}
When $\om_k \neq \om^*$, we can see that $F^*(\om_k)>0$ and $D_\tau(G^{d^*(\om_k)}) \geq b > 0$, which gives $\om_{k+1}>\om_k$ from \eqref{eq:increment}. Thus, $\{\om_k\}$ is strictly increasing. When $\om_k = \om^*$, we have $F^*(\om_k) = 0$ and $\om_{k+1}=\om_k$, which indicates that the sequence has converged. Therefore, we have $\om_k \to \om^*$. Next, we prove the convergence rate in \eqref{eq:rate}. From \eqref{eq:slopebounds} and \eqref{eq:increment}, we have
\begin{equation*}
 \om^*-\om_{k+1} = \om^*-\om_k-\frac{F^*(\om_k)}{D_\tau(G^{d_k})} \leq \om^*-\om_k-\frac{b(\om^*-\om_k)}{B} = \left(1-\frac bB\right)(\om^*-\om_k),
\end{equation*}
where the first inequality utilizes the fact from \eqref{eq:slopebounds} that 
\begin{equation}\label{eq:slopebounds2} 
    b(\om^*-\om) \leq F^*(\om) \leq B(\om^*-\om), \qquad \forall 0 \leq \om \leq \om^*.
\end{equation}

Second, we prove (b). The sequence $\{\om_k\}$ is strictly increasing, and each individual $\om_k$ is associated with an individual policy $d_{k-1}$ from \eqref{eq:dinkelbach}. If the inner problem has a finite candidate set of policies, then the sequence $\{\om_k\}$ can only take finitely many values. Therefore, the sequence must terminate after finitely many iterations. If the iteration is terminated with condition $F^*(\om_{k+1}) \leq b \epsilon$, substituting it into \eqref{eq:slopebounds2} gives $\om^*-\om_{k+1} \leq \epsilon$. Since $\om_{k+1} = N_\tau(G^{d_k})/D_\tau(G^{d_k})$, we have $\Om_\tau(G^{d_k}) = \om_{k+1} \geq \om^* - \epsilon$, which proves that $d_k$ is Omega $\epsilon$-optimal.
\end{proof}

From the above proof and \eqref{eq:slopebounds2}, we can also derive the following \emph{error bound} of the Omega ratio for the policy at the $k$-th iteration.
\begin{equation*}\label{eq:error_bound}
  0 \leq \om^*-\Om_\tau(G^{d_k}) = \om^*-\om_{k+1} \leq \frac{F^*(\om_{k+1})}{b}, \qquad \forall k=0,1,2,\ldots.
\end{equation*} 
If we further utilize the fact that $F^*(\om_{k+1}) \leq F^*(\om_k)$, we can also have a looser but neater error bound as follows.
\begin{equation*}\label{eq:error_bound2}
  0 \leq \om^*-\Om_\tau(G^{d_k}) \leq \frac{F^*(\om_k)}{b}, \qquad \forall k=0,1,2,\ldots.
\end{equation*}

With Theorem~\ref{thm:dinkelbach}, we can see that the Omega ratio optimization can be solved by iteratively solving the inner parametric MDPs in \eqref{eq:F} and updating the ratio parameter $\om$ in \eqref{eq:dinkelbach}. 
The convergence rate of the outer iteration is linear with a contraction factor $1-b/B$. Since $F^*(\om)$ is strictly decreasing, we may choose other root-finding methods such as bisection or secant method to find the root of $F^*(\om)$. However, the ratio iteration method in Theorem~\ref{thm:dinkelbach} has a monotone property that the sequence $\{\om_k\}$ is strictly increasing and converges to $\om^*$ from below, which is useful in practice since it provides a lower bound on the optimal Omega ratio $\om^*$. Moreover, our ratio iteration method usually exhibits fast convergence since it well utilizes the property of the inner MDPs to update $\om$. The numerical experiments later in Section~\ref{sec:numerical} show that our method converges within a very few iterations.
When the root $\om^*$ is found, the associated inner optimizer $d^*(\om^*)$ is an Omega optimal policy, as indicated by Theorem~\ref{thm:bilevel_reformulation}. When the outer problem is terminated with a tolerance that $F^*(\om_{k+1}) \leq b \epsilon$, the selected policy $d_k$ in \eqref{eq:dinkelbach} is an Omega $\epsilon$-optimal policy with a guaranteed performance bound in \eqref{eq:finite_stop}. 

The above optimization framework is valid for all three Omega ratio MDPs in \eqref{eq:cumulative_problems} and \eqref{eq:stationary_problem}. In the following sections, we will focus on developing effective methods to solve the inner parametric MDPs in \eqref{eq:F} for the accumulated rewards in finite-horizon and infinite-horizon discounted MDPs and the one-step rewards in stationary MDPs, respectively.

\section{Omega Ratio Optimization in Finite-Horizon MDPs}\label{sec:finite}
In this section, we focus on the Omega ratio optimization for finite-horizon MDPs with cumulative rewards, which is defined as the first problem in \eqref{eq:cumulative_problems}. 
For the inner parametric MDP in \eqref{eq:F}, we can see that the objective is an expected utility of the random return $u_\om(G^d - \tau)$, whose nonlinearity and nonadditivity make the dynamic programming inapplicable. However, we can augment the state space to include the history reward information, which allows us to apply dynamic programming to solve the inner parametric MDPs.

In finite-horizon MDPs, the random return $G^d$ is a sum of random rewards over the horizon, which is specifically denoted by $G^{d,s_0}_{0:T}$ in \eqref{eq:returns}. The inner parametric MDP in \eqref{eq:F} is further specified as 
\begin{equation}\label{eq:F_finite}
 F^*(\om) = \sup_{d\in\mathcal D^{\rm HR}}\E [u_\om(G^{d,s_0}_{0:T}-\tau)] = \sup_{d \in \mathcal D^{\rm HR}}\{N_\tau(G^{d,s_0}_{0:T})-\om D_\tau(G^{d,s_0}_{0:T})\}, \qquad \om \in \mathbb R^+.
\end{equation}
We further introduce an auxiliary variable $Z_t$ to represent the accumulated reward up to time~$t$, which is defined recursively as follows.
\begin{equation}\label{eq:accumulated}
 Z_0:=0,\quad Z_{t+1}:=Z_t+R_t, \qquad t=0,1,\ldots,T-1.
\end{equation}
The accumulated reward $Z_t$ is a random variable that depends on the history of the MDP up to time $t$. 
The augmented state at time $t$ is defined as $\tilde S_t := (S_t,Z_t)$. The action space is the same as $\cA$ of the original MDP. 
The state transition kernel of the augmented MDP is defined as follows.
\begin{equation}\label{eq:augmented_kernel}
 \tilde P_t(s',z'|s,z,a) := \Pp(S_{t+1}=s',Z_{t+1}=z'|S_t=s,Z_t=z,A_t=a) = K_t(s',z'-z|s,a),
\end{equation}
where $K_t(s',r|s,a)$ is the original transition kernel of the MDP defined in \eqref{eq:kernel}. The augmented state $\tilde S_t$ is Markovian, and the augmented MDP has the same horizon $T$ and initial state $(S_0,Z_0)$. The augmented MDP is a standard finite-horizon MDP with the augmented state $\tilde S_t$, action space $\cA$, and transition kernel $\tilde P_t(s',z'|s,z,a)$. 

On this newly defined augmented MDP, we can apply dynamic programming to solve the inner parametric MDP in \eqref{eq:F_finite}, where the parameter $\om$ is fixed. The policy is denoted by $\tilde d = (\tilde d_0, \tilde d_1, \ldots, \tilde d_{T-1})$, where $\tilde d_t$ is the decision rule of the augmented MDP at time $t$. The objective is defined as the expected utility of the accumulated reward at the terminal time $T$, which is $\mathbb E[u_\om(Z_T-\tau)]$. Similar to the standard finite-horizon MDP with expectation objective, we define $V^{\tilde d}_{t,\om}(s,z)$ as the value function of the augmented MDP at time $t$ with augmented state $(s,z)$ and policy $\tilde d$, which equals the expected utility $\mathbb E^{\tilde d}[u_\om(Z_T-\tau)]$ at terminal time $T$ when we start with an initial augmented state at $t$ as $\tilde S_t = (s,z)$. Therefore, we can derive that the value function of the augmented MDP has the following recursive form.
\begin{align}
 V^{\tilde d}_{T,\om}(s,z)&:=\mathbb E^{\tilde d}[u_\om(Z_T-\tau)|\tilde S_T = (s,z)] = (z-\tau)^+ - \om (\tau-z)^+, \nonumber\\
 V^{\tilde d}_{t,\om}(s,z)&:=\mathbb E^{\tilde d}[u_\om(Z_T-\tau)|\tilde S_t = (s,z)] = \sum_{a}\tilde d_t(a|s,z)\sum_{s',r}\tilde P_t(s',z+r|s,z,a)V^{\tilde d}_{t+1,\om}(s',z+r) \nonumber\\
  &= \sum_{a}\tilde d_t(a|s,z)\sum_{s',r}K_t(s',r|s,a)V^{\tilde d}_{t+1,\om}(s',z+r),   \quad t=T-1,\ldots,0, \nonumber
\end{align}
where $\tilde d_t(a|s,z)$ is the probability of taking action $a$ in augmented state $(s,z)$. We can see that the above recursion is a standard Bellman equation for finite-horizon MDPs with a \emph{zero} one-step reward and a terminal utility function $u_\om(Z_T-\tau)$.
Since the above augmented MDP is a standard finite-horizon MDP, its optimal policy can be obtained by backward induction, which can be a Markovian deterministic policy on the augmented state \citep{puterman1994}. Therefore, we limit the policy class to be Markovian deterministic on the augmented state space, which is denoted by $\tilde{\mathcal D}^{\rm MD}$. The \emph{optimal value function} of the augmented MDP is
\begin{equation*}
  V^*_{t,\om}(s,z) := \max_{\tilde d \in \tilde{\mathcal D}^{\rm MD}} V^{\tilde d}_{t,\om}(s,z) , \qquad t=0,1,\ldots,T,  
\end{equation*}
which can be recursively computed by the following \emph{Bellman optimality equation} on the augmented state space.
\begin{align}
 V^*_{T,\om}(s,z) &= (z-\tau)^+ - \om (\tau-z)^+, \label{eq:finite_terminal}\\
 V^*_{t,\om}(s,z) &= \max_{a \in \mathcal A}\left\{\sum_{s',r}K_t(s',r| s,a)V^*_{t+1,\om}(s',z+r)\right\},
   \quad t=T-1,\ldots,0. \label{eq:finite_dp}
\end{align}
We can verify that the optimal value function at time $t=0$, $V^*_{0,\om}(s,0)$, is exactly the optimal value of the inner parametric MDP in \eqref{eq:F_finite}, which is stated by the following theorem.

\begin{theorem}[Equivalence and sufficient policy class]\label{thm:finite_dp}
For a finite-horizon MDP with finite-support rewards, recursion \eqref{eq:finite_terminal}-\eqref{eq:finite_dp} satisfies
\begin{equation}\label{eq:finite_equivalence}
 F^*(\om)=\max_{d\in\mathcal D^{\rm HD}}\E_{s_0}^d[u_\om(G_{0:T}^{d,s_0}-\tau)] = \max_{\tilde d \in \tilde{\mathcal D}^{\rm MD}}\E_{s_0}^{\tilde d}[u_\om(Z_T-\tau)] = V^*_{0,\om}(s_0,0).
\end{equation}
Under Assumption~\ref{ass:denominator}, the Omega ratio finite-horizon MDP has an optimal Markovian deterministic augmented-state decision rule $\tilde d^*_t : (\mathcal S,\mathcal Z) \to \mathcal A$, which is history-dependent deterministic in the original state. 
\end{theorem}
\begin{proof}
At the terminal time $T$, the realized utility depends on the history only through $Z_T$. Suppose the recursion at $t+1$ is an upper bound on the conditional performance of every continuation policy. Given any history ending at $(s,z)$ and action $a$, the joint law of the next state and reward is $K_t(\cdot,\cdot| s,a)$. The tower property and the induction hypothesis bound conditional performance by the corresponding summand in \eqref{eq:finite_dp}. Randomization over actions cannot exceed its maximum. Choosing a maximizing action and the induction-optimal continuation attains the bound. Backward induction proves the conditional statement and hence~\eqref{eq:finite_equivalence}.
\end{proof}

When the optimal policy of the augmented MDP $\tilde d^*$ is obtained, we can implement it in the original MDP by maintaining the accumulated reward $Z_t$ and taking action $\tilde d^*(S_t,Z_t)$ at time $t$. That is, the optimal history-dependent deterministic policy $d^*$ of the original MDP is represented by 
\begin{equation*}
 d^*_{t}(H_t) = \tilde d^*_{t}(S_t,R_0+R_1+\cdots+R_{t-1}), \qquad t=0,1,\ldots,T-1,
\end{equation*}
where $H_t=(S_0,A_0,R_0,\ldots,S_{t-1},A_{t-1},R_{t-1},S_t)$ is the history of the original MDP up to time $t$ and $R_{t-1} \equiv 0$ if $t=0$ for the sake of consistency. Since the support of random rewards is finite, the accumulated reward $Z_t$ can only take finitely many values. Therefore, the augmented state space $(\mathcal S,\mathcal Z)$ is finite and the optimal policy $\tilde d^*$ or $d^*$ can be computed by backward induction in \eqref{eq:finite_terminal}-\eqref{eq:finite_dp}. The Omega ratio of the selected policy $\tilde d^*$ can be evaluated by computing the partial moments of the numerator and denominator, which is similar to the value function and omitted for simplicity. Therefore, with the inner parametric MDP solved by augmented-state dynamic programming with Theorem~\ref{thm:finite_dp}, we can implement the ratio iteration method in Theorem~\ref{thm:dinkelbach} to find the optimal Omega ratio $\om^*_T$ and the associated Omega-optimal policy $d^*$, which is summarized in Algorithm~\ref{alg:finite}. Note that the output of the algorithm can be an $\epsilon$-approximate optimal Omega ratio and the associated $\epsilon$-optimal policy. When $\epsilon=0$, it outputs the true optima $\om^*_T$ and $d^*$. The convergence and optimality of Algorithm~\ref{alg:finite} are guaranteed by Theorems~\ref{thm:root}, \ref{thm:dinkelbach}, and \ref{thm:finite_dp}.

\begin{algorithm}[tb]
\caption{Omega ratio optimization for accumulated rewards of finite-horizon MDPs}\label{alg:finite}
\begin{algorithmic}[1]
\State Input: kernel $K_t$, initial state $s_0$, target $\tau$, horizon $T$, tolerance $\epsilon \geq 0$, denominator bound $b>0$.
\State Construct reachable augmented states; set $\om \gets 0$.
\Loop
  \State Solve augmented MDP \eqref{eq:finite_terminal}-\eqref{eq:finite_dp}, and record policy $\tilde d^*$ or $d^*$ and value $V^*_{0,\om}(s_0,0)$.
  \State Set $F^*(\om) \gets V^*_{0,\om}(s_0,0)$.
  \State Evaluate the Omega ratio under the current policy $d^*$: $\om' \gets \Omega_\tau(G^{d^*,s_0}_{0:T})$.
  \If{$F^*(\om) \leq b\epsilon$}
    \State break.
  \EndIf
  \State Update $\om \gets \om'$.
\EndLoop
\State Output: ${\om}^*_T = \om'$ and the corresponding $\epsilon$-optimal policy $\tilde d^*$ or $d^*$.
\end{algorithmic}
\end{algorithm}

\section{Omega Ratio Optimization in Infinite-Horizon MDPs}\label{sec:infinite}
In this section, we extend the Omega ratio optimization to infinite-horizon MDPs. We first consider the discounted cumulative reward case, and then discuss the stationary one-step reward case. The main idea of Omega optimization is the same as that in Section~\ref{sec:framework}, which is to decompose the original problem into a bilevel optimization problem. The main difference is that the inner parametric MDP in infinite-horizon discounted MDPs is more challenging to solve than that in finite-horizon MDPs, since the augmented state space is infinite and the value function may be unbounded. We propose a centered Bellman optimality equation with contraction to address this challenge and a closed-form solution of optimal value function in tailed region of unbounded states is also derived. 

\subsection{Discounted cumulative rewards}\label{subsec:discounted}
In an infinite-horizon MDP with discount factor $\gamma\in(0,1)$, we usually assume that the transition probabilities and reward function are time homogeneous. Our objective is to optimize the Omega ratio of the random return $G_{\gamma,\infty}^{d,s_0}$ in \eqref{eq:returns}. In this subsection, we simplify the notation and write $G_{\gamma,\infty}^{d,s_0}$ as $G_{\gamma,\infty}$ if no confusion arises. We have the following bound on $G_{\gamma,\infty}$.
\begin{equation}\label{eq:discount_bound}
 |G_{\gamma,\infty}| \leq C:=\frac{M_r}{1-\gamma}, \qquad {\rm where} ~ M_r := \max\{|r|:K(s',r| s,a)>0\}.
\end{equation}
The optimal value function of the parametric MDP in \eqref{eq:F} is further specified as 
\begin{equation}\label{eq:discount_F}
  F^*(\om) = \sup_{d \in \mathcal D^{\rm HR}}\E^d_{s_0}[u_\om(G_{\gamma,\infty}-\tau)] = \sup_{d \in \mathcal D^{\rm HR}}\{N_\tau(G_{\gamma,\infty}) - \om D_\tau(G_{\gamma,\infty}) \}, \qquad \om \in \mathbb R^+,
\end{equation}
where the initial state is fixed as $s_0$, which is a common way in the analysis of infinite-horizon discounted MDPs.
Theorems~\ref{thm:root} and \ref{thm:dinkelbach} in Section~\ref{sec:framework} can be applied once an exact inner optimizer of \eqref{eq:discount_F} is available and Assumption~\ref{ass:denominator} holds. Therefore, the principal issue is how to solve the inner parametric MDP \eqref{eq:discount_F}. 

With a slight abuse of notation, we define $Z_t$ to be the discounted accumulated reward up to time $t$ and its normalized excess over the target $\tau$ as $Y_t$,  respectively,
\begin{equation}\label{eq:normalized_state}
 Z_t:=\sum_{k=0}^{t-1}\gamma^k R_k,\qquad
 Y_t:=\frac{Z_t-\tau}{\gamma^t},
\end{equation}
where we set $Z_0=0$. Then we have the following recursion for $Y_t$
\begin{equation}\label{eq:y_update}
 Y_0=-\tau,\qquad Y_{t+1}=\frac{Y_t+R_t}{\gamma}.
\end{equation}
The normalization of the variable $Y_t$ can rewrite \eqref{eq:y_update} as $Y_{t} = -R_t + \gamma Y_{t+1}$, which is similar to the form in standard discounted MDPs. $Y_t$ can be interpreted as the \emph{normalized gap} between the accumulated reward $Z_t$ and the target $\tau$. In contrast, using $Z_t$ directly requires the update $Z_{t+1}=Z_t+\gamma^tR_t$ with a time-dependent weight $\gamma^t$, which may cause difficulty in recursive analysis. Therefore, we use $Y_t$ instead of $Z_t$ as auxiliary variable. 

With the auxiliary variable $Y_t$, we augment the system state to be $\tilde S_t := (S_t,Y_t)$, which is Markovian and time homogeneous. In the augmented MDP, $S_t$ and $R_t$ are evolving the same as the original MDP, while $Y_t$ is updated according to \eqref{eq:y_update}. The transition kernel of the augmented MDP is defined as follows.
\begin{equation}\label{eq:augmented_transition}
 \tilde P(s',y' | s,y,a) := \sum_{r}K(s',r| s,a) \cdot \mathbb{I}_{\{y' = \frac{y+r}{\gamma}\}} = K(s',\gamma y'-y | s,a),
\end{equation}
where $\mathbb{I}_{\{\cdot\}}$ is an indicator function. Stationary randomized policy $\tilde d$ is a distribution from augmented state space $\mathcal S \times \mathbb{R}$ to action space $\mathcal A$. From the above discussion, we can see that $-Y_0$ can be interpreted as the target and by default we set $Y_0=-\tau$. We define the value function of the augmented MDP with initial state $(s_0,y)$ under policy $\tilde d$ as the expected utility of the random return $y+G_{\gamma, \infty}$, i.e.,
\begin{equation}\label{eq:discount_value}
 V^{\tilde d}_\om(s_0,y) := \E^{\tilde d}[u_\om(y+G_{\gamma, \infty})|\tilde S_0=(s_0,y)].
\end{equation}
Obviously, when $y = -\tau$, the above value function 
is exactly the objective of the inner parametric MDP \eqref{eq:discount_F}. We extend the value function \eqref{eq:discount_value} at $t=0$ and derive a recursive form 
\begin{eqnarray}\label{eq:discount_value_recursive}
 V^{\tilde d}_\om(s_0,y) &=& \E^{\tilde d}[u_\om(y + \sum_{t=0}^{\infty}\gamma^t R_t)|\tilde S_0=(s_0,y)] \nonumber\\
 &=& \E^{\tilde d}[u_\om(y+R_0+\gamma \sum_{t=0}^{\infty}\gamma^t R_{t+1})|\tilde S_0=(s_0,y)] \nonumber\\
 &=& \E^{\tilde d}[u_\om(\gamma (\frac{y + R_0}{\gamma} + \sum_{t=0}^{\infty}\gamma^t R_{t+1} ))|\tilde S_0=(s_0,y)] \nonumber\\
 &=& \gamma \E^{\tilde d}[u_\om(\frac{y + R_0}{\gamma} + \sum_{t=0}^{\infty}\gamma^t R_{t+1} )|\tilde S_0=(s_0,y)] \nonumber\\
 &=& \gamma \E^{\tilde d}\left[\E[u_\om(\frac{y + R_0}{\gamma} + G_{\gamma, \infty})|\tilde S_1=(s',\frac{y + R_0}{\gamma})]\Big|\tilde S_0=(s_0,y), A_0=a \right] \nonumber\\
 &=& \gamma \sum_{a\in \cA} \tilde d(a|s_0,y) \sum_{s',r}K(s',r | s_0,a) \cdot V^{\tilde d}_\om\Big(s',\frac{y + r}{\gamma}\Big),
\end{eqnarray}
where the fourth equality uses the \emph{positive homogeneity} of $u_\om(\cdot)$ in \eqref{eq:utility}, the fifth equality uses \emph{the law of total expectation}, and the last equality recursively uses the definition of the value function \eqref{eq:discount_value} and the state transition probability \eqref{eq:augmented_transition}. Therefore, from the recursive form of value functions in \eqref{eq:discount_value_recursive}, we can see that $V^{\tilde d}_\om(s_0,y)$ satisfies the Bellman equation in discounted MDPs with the augmented state $(s,y)$, which is the same as the standard discounted MDPs with \emph{expectation objective}. 

\begin{remark}
  Value functions \eqref{eq:discount_value} can also be interpreted as a standard discounted MDP with horizon $T \to \infty$ where the utility function is applied to the terminal return $Y_T$ with discount $\gamma^T$, and the one-step reward is always set to zero, i.e., $V^{\tilde d}_\om(s_0,y) = \lim\limits_{T \to \infty} \E^{\tilde d}[0+\gamma 0+\cdots + \gamma^{T-1}0 + \gamma^T u_\om(Y_T)|\tilde S_0=(s_0,y)] = \lim\limits_{T \to \infty} \E^{\tilde d}[u_\om(\gamma^T Y_T)|\tilde S_0=(s_0,y)]$.
  It is parallel to the finite-horizon case in Section~\ref{sec:finite}. However, note that the augmented state space is infinite since $y \in \R$, which makes the inner parametric MDP in \eqref{eq:discount_F} more challenging to solve than that in finite-horizon MDPs. The augmented state $Y_T$ may go to infinity when $T \to \infty$, which indicates that the system state and $V^{\tilde d}_\om(s_0,y)$ may grow unboundedly along with $y$. Therefore, the standard contraction argument for discounted MDPs with bounded value functions cannot be applied directly. We propose a centered Bellman optimality equation to resolve this issue. 
\end{remark}

Since the above augmented MDP is a discounted MDP with expectation objective, we can apply the dynamic programming principle to solve the inner parametric MDP in \eqref{eq:discount_F}. The optimal value function of the augmented MDP with initial state $(s_0,y)$ can be expressed as
\begin{equation}\label{eq:discount_value_augmented}
 V^*_\om(s_0,y) := \sup_{\tilde d \in \tilde{\mathcal D}^{\rm SR}}\E_{(s_0,y)}^{\tilde d} [u_\om(y+G_{\gamma,\infty})], \qquad s_0 \in \cS, y \in \R.
\end{equation}
Similar to \eqref{eq:discount_value_recursive}, by using the positive homogeneity of $u_\om(\cdot)$ and the law of total expectation, we can derive that $V^*_\om(\cdot,\cdot)$ satisfies the following \emph{Bellman optimality equation}.
\begin{equation}\label{eq:discount_optimality_bellman}
 V^*_\om(s_0,y)=\gamma\max_{a\in\cA}
 \sum_{s',r}K(s',r|s_0,a)
 V^*_\om\!\left(s',\frac{y+r}{\gamma}\right), \qquad s_0\in \cS, y \in \R.
\end{equation}
Note that the above Bellman optimality equation is similar to the standard discounted MDPs, except that the one-step reward is always set to zero and the utility function is applied to the terminal return $y+G_{\gamma,\infty}$. We know that \eqref{eq:discount_optimality_bellman} has a solution $V^*_\om(\cdot,\cdot)=0$ if $V^*_\om$ is required to be bounded. However, the state space of the augmented MDP is unbounded since $y \in \mathbb R$. Thus, the value function $V^{\tilde d^*}_\om(s_0,y) = \E_{(s_0,y)}^{\tilde d^*}[u_\om(y+G_{\gamma,\infty})]$ grows linearly and unboundedly when $y \to \infty$. Although $V^*_\om(\cdot,\cdot)=0$ is a solution to \eqref{eq:discount_optimality_bellman}, it is not unique and does not represent the true optimal value in \eqref{eq:discount_value_augmented}. Next, we will show that \eqref{eq:discount_optimality_bellman} has another \emph{unbounded} solution which truly represents the optimal value function defined in~\eqref{eq:discount_value_augmented}.

Since $u_\om(y)$ is unbounded when $y$ grows infinity, we define a \emph{centered reward function} $c_\om(y,r)$ to bound the growth of $u_\om(y)$, i.e.,
\begin{equation}\label{eq:centered_reward}
 c_\om(y,r) := u_\om(y+r)-u_\om(y), \qquad y \in \R, r \in \mathcal R.
\end{equation}
It is easy to verify that $c_\om(y,r)$ is bounded, i.e., $|c_\om(y,r)| \leq L_\om M_r$ for any $y \in \R$ and $r \in \mathcal R$.
With \eqref{eq:y_update}, we have $Y_{t+1} = (Y_t + R_t)/\gamma$, thus
\begin{equation*}
  c_\om(Y_t,R_t) = u_\om(Y_t + R_t) - u_\om(Y_t) = u_\om(\gamma Y_{t+1}) - u_\om(Y_t) = \gamma u_\om(Y_{t+1}) - u_\om(Y_t).
\end{equation*}
Telescoping the above equation from $t=0$ to $n-1$, we have
\begin{equation*}
 \sum_{t=0}^{n-1}\gamma^t c_\om(Y_t,R_t) = \sum_{t=0}^{n-1}\left[\gamma^{t+1}u_\om(Y_{t+1})-\gamma^tu_\om(Y_t)\right] = \gamma^n u_\om(Y_n)-u_\om(Y_0) = u_\om(\gamma^n Y_n) - u_\om(Y_0).
\end{equation*}
Substituting $Y_0=y$ and \eqref{eq:normalized_state} into the above equation, we have
\begin{equation*}
 \sum_{t=0}^{n-1}\gamma^t c_\om(Y_t,R_t) = u_\om\left(y+\sum_{t=0}^{n-1}\gamma^t R_t \right) - u_\om(y).
\end{equation*}
Since $c_\om(y,r)$ is bounded, the above telescoping sum is also bounded when $n \to \infty$. Therefore, we have 
\begin{equation}\label{eq:bounded_telescoping}
 \sum_{t=0}^{\infty}\gamma^t c_\om(Y_t,R_t) = u_\om\left(y+G_{\gamma,\infty} \right) - u_\om(y), \qquad y \in \R.
\end{equation}
That is, the difference between two unbounded utilities is bounded by the telescoping sum of the centered reward function $c_\om(y,r)$, which is also a bounded value function in standard discounted MDPs. Note that \eqref{eq:bounded_telescoping} holds for any policy $\tilde d \in \tilde{\mathcal D}^{\rm SR}$ even $\tilde d \in \tilde{\mathcal D}^{\rm HR}$, and any initial state $y \in \R$.

Taking conditional expectation on both sides of \eqref{eq:bounded_telescoping} under policy $\tilde d$ and initial state $(Y_0,R_0)=(s_0,y)$, we can define a bounded value function $W^{\tilde d}_\om(s_0,y)$ as the difference between the value function $V^{\tilde d}_\om(s_0,y)$ and the utility function $u_\om(y)$, i.e.,
\begin{equation}\label{eq:centered_value}
 W^{\tilde d}_\om(s_0,y) := \mathbb E^{\tilde d}_{s_0,y} \left\{\sum_{t=0}^{\infty}\gamma^t c_\om(Y_t,R_t)\right\} = V^{\tilde d}_\om(s_0,y)-u_\om(y), \qquad s_0\in \cS, y \in \R.
\end{equation}
Since $W^{\tilde d}_\om(\cdot,\cdot)$ is always bounded, we can apply the standard contraction argument in discounted MDPs to show that $W^{\tilde d}_\om(s_0,y)$ is the \emph{unique} solution of a \emph{centered Bellman equation}.
\begin{equation}\label{eq:centered_bellman_equation}
  W^{\tilde d}_\om(s_0,y) = \sum_{a\in \cA} \tilde d(a|s_0,y) \sum_{s',r}K(s',r | s_0,a) \left[c_\om(y,r)+\gamma W^{\tilde d}_\om\Big(s',\frac{y + r}{\gamma}\Big)\right], \quad s_0\in \cS, y \in \R.
\end{equation}
Since \eqref{eq:centered_bellman_equation} is a standard discounted MDP with bounded reward $c_\om(y,r)$, we can see that its optimal value can be obtained by \emph{stationary deterministic} policies. Thus, we define its optimal value function
\begin{equation}\label{eq:centered_optimal_value}
 W^*_\om(s_0,y) := \max_{\tilde d \in \tilde{\mathcal D}^{\rm SD}} W^{\tilde d}_\om(s_0,y) = V^*_\om(s_0,y) - u_\om(y), \quad s_0\in \cS, y \in \R.
\end{equation}
The bounded optimal value function $W^*_\om(\cdot,\cdot)$ is the \emph{unique} solution of the following set of \emph{centered Bellman optimality equations}.
\begin{equation}\label{eq:centered_bellman_optimality}
 W^*_\om(s_0,y) = \max_{a\in\cA}
 \sum_{s',r}K(s',r|s_0,a)
 \left[c_\om(y,r)+\gamma W^*_\om\!\left(s',\frac{y+r}{\gamma}\right)\right], \qquad s_0\in \cS, y \in \R.
\end{equation}  
Similar to the standard discounted MDPs, we can define a \emph{centered Bellman optimality operator} $\mathbb T^*_\om$ for any bounded measurable function $W(\cdot,\cdot)$ and derive the following theorem. 
\begin{equation}\label{eq:centered_bellman_operator}
 (\mathbb T^*_\om W)(s_0,y) := \max_{a\in\cA}
 \sum_{s',r}K(s',r|s_0,a)
 \left[c_\om(y,r)+\gamma W\!\left(s',\frac{y+r}{\gamma}\right)\right], \qquad s_0\in \cS, y \in \R.
\end{equation}

\begin{theorem}[Centered Bellman optimality operator and optimal policies]\label{thm:discount}
\begin{itemize}
\item[(a)] The operator $\mathbb T^*_\om$ is a $\gamma$-contraction on the space of bounded measurable functions on $\cS\times\R$ under the supremum norm. Its unique fixed point $W^*_\om$ is bounded and satisfies $\norm{W^*_\om}_\infty \leq L_\om C$.
\item[(b)] A stationary deterministic policy $\tilde d^*(s,y)$ selecting a maximizing action in \eqref{eq:centered_bellman_optimality} attains the inner optimum in \eqref{eq:discount_F}. In particular,
\begin{equation}\label{eq:discount_initial}
 F^*(\om) = V^*_\om(s_0,-\tau) = W^*_\om(s_0,-\tau) + u_\om(-\tau).
\end{equation}
\end{itemize}
\end{theorem}
\begin{proof}
The boundedness of $c_\om$ makes $\mathbb T^*_\om$ a self-map on bounded measurable functions. Finite actions and finite sums ensure measurability. For any two such functions $W$ and $W'$, by using the triangle inequality, we can verify that $\mathbb T^*_\om$ is a $\gamma$-contraction 
\[
 \norm{\mathbb T^*_\om W-\mathbb T^*_\om W'}_\infty
 \leq\gamma\norm{W-W'}_\infty.
\]
The contraction mapping theorem directly gives that $W^*_\om$ is the unique fixed point of $\mathbb T^*_\om$. Since the centered reward is bounded as $$|c_\om(y,r)|\leq L_\om M_r, \qquad  \forall y \in \R, r \in \mathcal R,$$ it is directly derived that the telescoping sum of $c_\om(y,r)$ is bounded and satisfies $$\norm{W^*_\om}_\infty \leq \frac{\max|c_\om(y,r)|}{1-\gamma} \leq \frac{L_\om M_r}{1-\gamma} = L_\om C.$$

With \eqref{eq:bounded_telescoping}, we can see that the right-hand side converges uniformly over reward paths. Taking expectations and suprema directly derives the relation equations \eqref{eq:centered_value} and \eqref{eq:centered_optimal_value}, respectively. Therefore, we have $V^*_\om = W^*_\om + u_\om$, which is also the solution to \eqref{eq:discount_value_augmented} or \eqref{eq:discount_optimality_bellman}. From \eqref{eq:centered_value} and \eqref{eq:centered_optimal_value}, we can see that $u_\om$ has nothing to do with the policy $\tilde d$. Therefore, an optimal policy $\tilde d^* \in \tilde{\mathcal D}^{\rm SD}$ attaining $W^*_\om$ can also attain $V^*_\om$, it also attains the inner optimum in \eqref{eq:discount_F} when $y=-\tau$. That is, we have $F^*(\om) = V^*_\om(s_0,-\tau) = W^*_\om(s_0,-\tau) + u_\om(-\tau)$. 
\end{proof}

With Theorem~\ref{thm:discount}, we can solve the inner parametric MDP in \eqref{eq:discount_F} by solving the centered Bellman optimality equations in \eqref{eq:centered_bellman_optimality}. When $W^*_\om$ is obtained as the unique fixed point of $\mathbb T^*_\om$, we have $V^*_\om = W^*_\om + u_\om$ and the value of $F^*(\om)$ is obtained by $V^*_\om(s_0, -\tau)$, as given in \eqref{eq:discount_initial}. Note that, although stationary deterministic policy $\tilde d^*$ is optimal for the augmented MDP, the corresponding policy $d^*$ in the original MDP is \emph{history-dependent} and \emph{deterministic}, since the augmented state $Y_t$ depends on the entire history $H_t$. Their relation is given by
\begin{equation*}
 d^*_t(H_t) = \tilde d^*(S_t,Y_t),
\end{equation*}
where $Y_t = (\sum_{k=0}^{t-1}\gamma^k R_k - \tau)/\gamma^t$ is computed from the reward history $(R_0,\ldots,R_{t-1})$ and the target $\tau$ by \eqref{eq:normalized_state}.

The centered Bellman optimality equation \eqref{eq:centered_bellman_optimality} or operator \eqref{eq:centered_bellman_operator} is a standard discounted MDP with bounded reward $c_\om(y,r)$, we can apply the standard value iteration or policy iteration to solve it. However, the augmented state space is unbounded since $y \in \mathbb R$, which makes the computation challenging. Fortunately, we find that when $|y|$ is large enough, the optimal value function $V^*_\om(s_0,y)$ has a simple closed-form and can be obtained without solving the whole Bellman optimality equations.

Let $m^*(s_0)$ be the maximal expected discounted reward from initial state $s_0$ and $d^*_m$ be the associated optimal policy, respectively, i.e.,
\begin{equation}\label{eq:discounted_mean_reward}
\begin{aligned}
 m^*(s_0) &:= \max_{d \in \mathcal D^{\rm SD}}\E^d_{s_0}[G_{\gamma,\infty}] = \max_{d \in \mathcal D^{\rm SD}}\E^d_{s_0}[\sum_{t=0}^{\infty} \gamma^t R_t], \qquad s_0 \in \cS, \\
 d^*_m &\in \argmax_{d \in \mathcal D^{\rm SD}}\E^d_{s_0}[G_{\gamma,\infty}].
\end{aligned}
\end{equation}
Obviously, the above problem \eqref{eq:discounted_mean_reward} is an ordinary discounted MDP with finite state space $\mathcal S$, which can be solved by standard value iteration or policy iteration. Since the utility function $u_\om(\cdot)$ has the piecewise-linear form \eqref{eq:utility}, the pathwise bound \eqref{eq:discount_bound} directly gives 
\begin{equation*}
 V^*_\om(s_0,y) = \sup_{\tilde d \in \tilde{\mathcal D}^{\rm SD}} \E^{\tilde d}_{s_0}[u_\om(y+G_{\gamma,\infty})] = \begin{cases}
 y + \sup_{d} \E^{d}_{s_0}[G_{\gamma,\infty}],  &y \geq C \geq |G_{\gamma,\infty}|,\\
 \om[y + \sup_{d} \E^{d}_{s_0}[G_{\gamma,\infty}]], &y \leq -C \leq -|G_{\gamma,\infty}|,
 \end{cases}
\end{equation*}
which is equivalently solved by $m^*(s_0)$ and $d^*_m$ in \eqref{eq:discounted_mean_reward}. Therefore, we directly have the following proposition for $V^*_\om(s_0,y)$ when $|y|$ is large.

\begin{proposition}[Closed-form solution of $V^*_\om(\cdot,\cdot)$ for large $|y|$]\label{lem:tails}
For any initial state $s_0 \in \cS$, we have
\begin{equation}\label{eq:tails}
 V^*_\om(s_0,y) = \begin{cases}
 y+m^*(s_0),&y\geq C,\\
 \om[y+m^*(s_0)],&y\leq-C,
 \end{cases}
\end{equation}
and there exists an optimal policy
\begin{equation}\label{eq:tails_policy}
 \tilde{d}^*(s_0,y) = d^*_m(s_0), \qquad \forall s_0 \in \cS, |y| \geq C.
\end{equation}
\end{proposition}
It is easy to verify that if $|Y_0|\geq C$, then we always have $|Y_t|\geq C$ for any time $t$ and policy~$\tilde d$. With Proposition~\ref{lem:tails}, the value domain of the augmented state can be truncated from $y \in \mathbb R$ to $y \in (-C,C)$ without loss of optimality. In practice, we can further discretize $(-C,C)$ into a \emph{finite} set $\mathcal Y$ with a small grid size $\Delta$. Thus, with the closed-form solution \eqref{eq:tails} and \eqref{eq:tails_policy} for $y \in \mathbb R/(-C,C)$, we only need to solve the \emph{finitely many} $W^*_\om(s_0,y)$ by using the centered Bellman optimality equation \eqref{eq:centered_bellman_optimality} for $y \in \mathcal Y$, which brings approximation errors but makes computation feasible. 

More specifically, since $V^*_\om = W^*_\om + u_\om$, with \eqref{eq:tails}, we can obtain the corresponding closed-form solution for $W^*_\om(s_0,y)$ when $|y|$ is large.
\begin{equation}\label{eq:tails_centered}
 W^*_\om(s_0,y) = \begin{cases}
 m^*(s_0),&y\geq C,\\
 \om m^*(s_0),&y\leq-C.
 \end{cases}
\end{equation}
Thus, we can apply the standard value iteration to solve the centered Bellman optimality equation \eqref{eq:centered_bellman_optimality} for $y \in \mathcal Y$. During the iteration procedure, we can use the closed-form solution \eqref{eq:tails_centered} as the boundary condition for $|y| \geq C$, which speeds up the convergence. We may also apply the policy iteration to solve \eqref{eq:centered_bellman_optimality} for $y \in \mathcal Y$. We can fix the tail policy as $\tilde d^*(s_0,y) = d^*_m(s_0)$ for $|y| \geq C$ and only update the policy for $y \in \mathcal Y$. The policy evaluation step can be solved by the standard linear equation solver for $y \in \mathcal Y$ and the tailed value function is fixed as \eqref{eq:tails_centered}. After $W^*_\om$ is obtained computationally, so is $V^*_\om$. Finally, we can obtain the inner optimum in \eqref{eq:discount_F} by $F^*(\om) = V^*_\om(s_0,-\tau) = W^*_\om(s_0,-\tau)+u_\om(-\tau)$, as given in \eqref{eq:discount_initial}.

\begin{algorithm}[ht]
\caption{Omega ratio optimization for discounted rewards of infinite-horizon MDPs}\label{alg:discount}
\begin{algorithmic}[1]
\State Input: kernel $K$, initial state $s_0$, target $\tau$, discount factor $\gamma$, tolerance $\epsilon \geq 0$, denominator bound $b>0$.
\State Initialize $\om \gets 0$.
\State Solve the discounted MDP in \eqref{eq:discounted_mean_reward} to obtain $m^*$ and $d^*_m$.
\Loop
\State Solve the inner parametric MDP in \eqref{eq:discount_F} by solving the centered Bellman optimality equation \eqref{eq:centered_bellman_optimality} for $|y| < C$ with the closed-form solution \eqref{eq:tails_centered} for $|y| \geq C$. Record the resulting policy $\tilde d^*$ or $d^*$, and the optimal value $W^*_\om$. 
\State Set $F^*(\om) \gets W^*_\om(s_0,-\tau)+u_\om(-\tau)$. 
\State Evaluate the Omega ratio under the current policy $d^*$:  $\om' \gets \Om_\tau(G_{\gamma,\infty}^{d^*,s_0})$.  
\If{$F^*(\om) \leq b\epsilon$}
    \State break.
  \EndIf
\State Update $\om \gets \om'$.
\EndLoop
\State Output: ${\om}_\gamma^* = \om'$ and the corresponding $\epsilon$-optimal policy $\tilde d^*$ or $d^*$.
\end{algorithmic}
\end{algorithm}

The above analysis and computation is summarized as Algorithm~\ref{alg:discount}. The convergence and optimality of the algorithm are guaranteed by Theorems~\ref{thm:root}, \ref{thm:dinkelbach}, and \ref{thm:discount}. Note that, in Line~5 of Algorithm~\ref{alg:discount}, the centered Bellman optimality equation \eqref{eq:centered_bellman_optimality} is usually approximately solved by discretizing the augmented state space $(-C,C)$ into a finite set $\mathcal Y$ with small grid size $\Delta$. We can choose a properly small $\Delta$ to control the approximation error. In some special case when the reward and discount factor are properly chosen, the possible states in $(-C,C)$ may be finite, and we can solve the centered Bellman optimality equation \eqref{eq:centered_bellman_optimality} exactly without discretization, which is illustrated later by examples in Section~\ref{sec:numerical}.

\subsection{Stationary one-period rewards}
We now study the Omega ratio of one-period rewards $G^d_{\rm st}$ when the Markov system reaches steady state, as defined in \eqref{eq:stationary_problem}. Assume the following unichain condition in addition to the stationary version of Assumption~\ref{ass:denominator}.
\begin{assumption}\label{ass:unichain}
Every stationary randomized policy induces a unichain Markov chain.
\end{assumption}
Unichain means that the Markov chain has a single recurrent class and possibly some transient states and it is a standard assumption in average-reward MDPs \citep{puterman1994}. With Assumption~\ref{ass:unichain}, the Markov chain has a unique stationary distribution $\bm \pi^d$, which is independent of the initial state. Policy $d$ affects $\bm \pi^d$, so does the distribution of $G^d_{\rm st}$ through \eqref{eq:stationary_law}. Periodicity does not affect the stationary distribution of the Markov chain, so it is not discussed in Assumption~\ref{ass:unichain}.   

We can also use the bilevel optimization framework in Section~\ref{sec:framework} to solve the stationary Omega ratio MDP in \eqref{eq:stationary_problem}. In this case, the inner parametric MDP in \eqref{eq:F} is specified as
\begin{equation}\label{eq:stationary_inner_problem}
 F^*(\om) = \sup_{d\in\mathcal D^{\rm HR}}\E [u_\om(G^d_{\rm st}-\tau)] = \sup_{d \in \mathcal D^{\rm HR}}\{N_\tau(G^d_{\rm st})-\om D_\tau(G^d_{\rm st})\}, \qquad \om \in \mathbb R^+.
\end{equation}
In the stationary case of infinite-horizon MDPs, the inner problem \eqref{eq:stationary_inner_problem} is a standard average-reward MDP with a transformed reward function $r_\om$ defined as
\begin{equation}\label{eq:stationary_r}
 r_\om(s,a) := \E[u_\om(R-\tau)|s,a] = n(s,a)-\om\ell(s,a),
\end{equation}
where $n(s,a)$ and $\ell(s,a)$ are the state-action partial moments defined as
\begin{align*}
 n(s,a)&:=\sum_{s',r}K(s',r|s,a)(r-\tau)^+,\\
 \ell(s,a)&:=\sum_{s',r}K(s',r|s,a)(\tau-r)^+.
\end{align*}
The partial moment transformation is applied to the realized reward before taking its conditional expectation, because, in general, $(\E[R|s,a]-\tau)^+ \ne \E[(R-\tau)^+ | s,a] = n(s,a)$.

Consequently, the inner parametric MDP problem \eqref{eq:stationary_inner_problem} is an average-reward MDP and its optimal value can be attained by a \emph{stationary deterministic} policy. Therefore, we can restrict the inner optimization in \eqref{eq:stationary_inner_problem} to $d \in \mathcal D^{\rm SD}$ which is a finite set, and we have
\begin{equation}\label{eq:stationary_inner}
 F^*(\om) = \sup_{d \in \mathcal D^{\rm HR}}\{N_\tau(G^d_{\rm st})-\om D_\tau(G^d_{\rm st})\} 
 = \max_{d \in \mathcal D^{\rm SD}}\left\{\lim_{T\to\infty}\frac1T\E^d\left[\sum_{t=0}^{T-1}r_\om(S_t,A_t)\right]\right\},
\end{equation}
where the second equality follows from the standard average-reward MDP theory \citep{puterman1994}.
Accordingly, the Bellman optimality equation for \eqref{eq:stationary_inner} is
\begin{equation}\label{eq:average_bellman}
 \eta^*_\om+g_\om(s)=\max_{a\in\cA}
 \left\{r_\om(s,a)+\sum_{s' \in \cS}P(s'|s,a)g_\om(s')\right\}, \qquad s \in \cS,
\end{equation}
where $P(s'|s,a)=\sum_r K(s',r|s,a)$, the scalar $\eta^*_\om$ is the optimal average reward of \eqref{eq:stationary_inner}, and the $|\cS|$-dimensional vector $\bm g_\om$ is called \emph{bias} or \emph{relative value function} of the average-reward MDP. It is known that \eqref{eq:average_bellman} has a solution $(\eta^*_\om,\bm g_\om)$, where $\eta^*_\om$ is unique and $\bm g_\om$ is unique up to an additive constant. Usually, one normalizes $\bm g_\om$ by setting $g_\om(s_{\mathrm{ref}})=0$ at a reference state $s_{\mathrm{ref}} \in \cS$.

Therefore, we can use the following theorem to summarize the above results of the stationary Omega ratio MDP in \eqref{eq:stationary_problem}.

\begin{theorem}[Stationary Omega optimization]\label{thm:stationary}
Under Assumptions~\ref{ass:denominator} and \ref{ass:unichain}, the Omega ratio MDP \eqref{eq:stationary_problem} for stationary rewards of infinite-horizon MDPs has inner parametric MDP \eqref{eq:stationary_inner}, which is an average-reward MDP with reward function \eqref{eq:stationary_r} and $F^*(\om)=\eta^*_\om$. The Omega ratio optimum is attainable by a stationary deterministic policy after a finite number of ratio iteration.
\end{theorem}

The statements in Theorem~\ref{thm:stationary} are in a straightforward manner following from the above analysis and Theorems~\ref{thm:root} and \ref{thm:dinkelbach}. We omit the proof for brevity. 
Therefore, we can use the standard policy iteration or value iteration algorithms to solve the Bellman optimality equation \eqref{eq:average_bellman} and obtain the inner optimum $F^*(\om)$ in \eqref{eq:stationary_inner}. The outer ratio iteration is the same as that in Algorithms~\ref{alg:finite} and \ref{alg:discount}. We can obtain $\om^*_{\rm st}$ of the stationary Omega ratio MDP by solving a series of average-reward MDPs in \eqref{eq:stationary_inner} with different $\om$. The optimal policy is the same as that of the inner average-reward MDP with parameter $\om^*_{\rm st}$. The pseudo code of the stationary Omega ratio optimization algorithm is omitted since it is similar to Algorithms~\ref{alg:finite} and \ref{alg:discount}.

\section{Numerical Experiments}\label{sec:numerical}
In this section, we present numerical experiments to illustrate the performance of the proposed Omega ratio optimization methods for finite-horizon, discounted infinite-horizon, and stationary infinite-horizon MDPs. 
The finite-horizon inner problem uses backward induction on $(s,z)$, the discounted inner problem uses policy iteration for the centered Bellman equation, and the stationary inner problem uses average-reward policy iteration. The outer iteration starts at $\omega_0=0$ and stops at $F^*(\omega_k)\leq b \epsilon = 10^{-10}$. 

\subsection{Simple example}\label{subsec:simple}
Consider $\cS=\{1,2\}$, $\cA=\{1,2\}$, and $S_0=1$. For each $(s,a)$, there are two outcomes of $(s',r)$ with the joint kernel:
\begin{equation*}\label{eq:revised_simple_kernel}
 \begin{gathered}
 K(2,q(s,a)\mid s,a)=p(s,a),\qquad
 K(1,-2\mid s,a)=1-p(s,a),\\
 p=\begin{pmatrix}0.80&0.55\\0.80&0.55\end{pmatrix},\qquad
 q=\begin{pmatrix}1&4\\2&4\end{pmatrix}.
 \end{gathered}
\end{equation*}
Thus, action~2 offers a larger favorable reward $4$ but also a larger probability of loss $-2$. The same time-homogeneous kernel is used both for finite-horizon ($T=3$) and infinite-horizon ($\gamma=0.5$) models. The target is $\tau=0$ and every stationary policy induces an irreducible~chain. 

\paragraph{An exact finite auxiliary state space.}
For the case of infinite-horizon discounted MDPs, the normalized coordinate in Subsection~\ref{subsec:discounted} obeys
\begin{equation*}\label{eq:revised_exact_lattice}
 Y_0=0,\qquad Y_{t+1}=2(Y_t+R_t).
\end{equation*}
Since rewards are integers, every reachable $Y_t$ in Subsection~\ref{subsec:discounted} is an even integer. Here $M_r=4$ and $C=M_r/(1-\gamma)=8$. Consequently, all auxiliary states $y$ in $(-C, C)$ lie in an \emph{exact} set 
\[
 \mathcal Y_{\rm int}=\{-6,-4,-2,0,2,4,6\}.
\]
Transitions from this set either remain in it or enter $|y|\geq8$, where Proposition~\ref{lem:tails} supplies the closed-form solution. 
Therefore, only $|\cS \times \mathcal Y_{\rm int}| = 2 \times 7 = 14$ augmented states are needed for solving the centered Bellman optimality equation \eqref{eq:centered_bellman_optimality}. No discretization is needed when we implement Algorithm~\ref{alg:discount} for this example. We can solve \eqref{eq:centered_bellman_optimality} exactly for these 14 interior states and use the closed-form solution for the tails. The closed-form solution is obtained by the mean-optimal policy for physical states, which is $d^*_m = (2,2)$ with mean $m^*=2.6$ from either initial state. The tail values are therefore $W^*_\omega(s,y)=2.6$ for $y\geq8$ and $W^*_\omega(s,y)=2.6\omega$ for $y\leq-8$. Thus, we have $V^*_\omega(s,y)=2.6+y$ for $y\geq8$ and $V^*_\omega(s,y)= 2.6\omega + y\omega$ for $y\leq-8$.

\begin{table}[!htbp]
\centering\renewcommand{\baselinestretch}{1.0}\small
\caption{The performance comparison of different policy classes with three different criteria in the common two-state example with initial state $S_0=1$ and $\tau=0$.}
\label{tab:revised_simple_results}
\begin{tabular}{llrrrr}
\toprule
Criterion & Policy & $\Omega_\tau$ & $\E[G]$ & $N_\tau$ & $D_\tau$ \\
\midrule
Finite $T=3$ & $\Omega$-optimal & 9.6000 & 2.5800 & 2.8800 & 0.3000 \\
 & Mean-optimal & 8.1331 & 3.9000 & 4.4468 & 0.5468 \\
 & Physical Markov-optimal & 8.4700 & 3.4288 & 3.8878 & 0.4590 \\
\midrule
Discounted $\gamma=0.5$ & $\Omega$-optimal & 8.1417 & 1.6179 & 1.8444 & 0.2265 \\
 & Mean-optimal & 6.1256 & 2.6000 & 3.1073 & 0.5073 \\
\midrule
Stationary & $\Omega$-optimal & 3.6000 & 1.0400 & 1.4400 & 0.4000 \\
 & Mean-optimal & 2.4444 & 1.3000 & 2.2000 & 0.9000 \\
\bottomrule
\end{tabular}
\end{table}

Table~\ref{tab:revised_simple_results} shows that maximizing the mean and maximizing the Omega ratio select different controls under all three criteria. 
In the finite-horizon case, ``physical Markov-optimal'' optimizes the Omega ratio over all time-dependent Markovian policies that observe $s$ but not history rewards. We can see that the finite-horizon optimum of Omega ratio is $9.6$, exceeding the best physical-state Markov-optimal ratio $8.4700$ and the mean policy's ratio $8.1331$. This validates the need of history-dependent policies.
In the infinite-horizon discounted case, the Omega optimum is $8.1417$, exceeding the mean-optimal ratio $6.1256$. In the stationary one-period reward case, the stationary Omega-optimal policy is $d^*=(1,1)$ with ratio $3.6$, whereas the stationary mean-optimal policy is $d^*_m=(2,2)$ with ratio $2.4444$. The expectation of rewards and partial moments are also reported in Table~\ref{tab:revised_simple_results}. The Omega-optimal policies have slightly smaller expected rewards than the mean-optimal policies, but they have largely smaller negative partial moments, which leads to a larger Omega ratio.

\begin{table}[!htbp]
\centering\renewcommand{\baselinestretch}{1.0}\small
\caption{Independent enumeration checks of optimal Omega ratios in three different criteria.}
\label{tab:revised_simple_verification}
\begin{tabular}{lrrrr}
\toprule
Criterion & States & Policies & Enumerated $\Omega^*_\tau$ & Outer solves \\
\midrule
Finite & 42 & 128 & 9.6000 & 4 \\
Discounted & 14 & 16,384 & 8.1417 & 3 \\
Stationary & 2 & 4 & 3.6000 & 3 \\
\bottomrule
\end{tabular}
\end{table}

\begin{figure}[!htbp]
\centering\renewcommand{\baselinestretch}{1.0}\small
\includegraphics[width=0.95\linewidth]{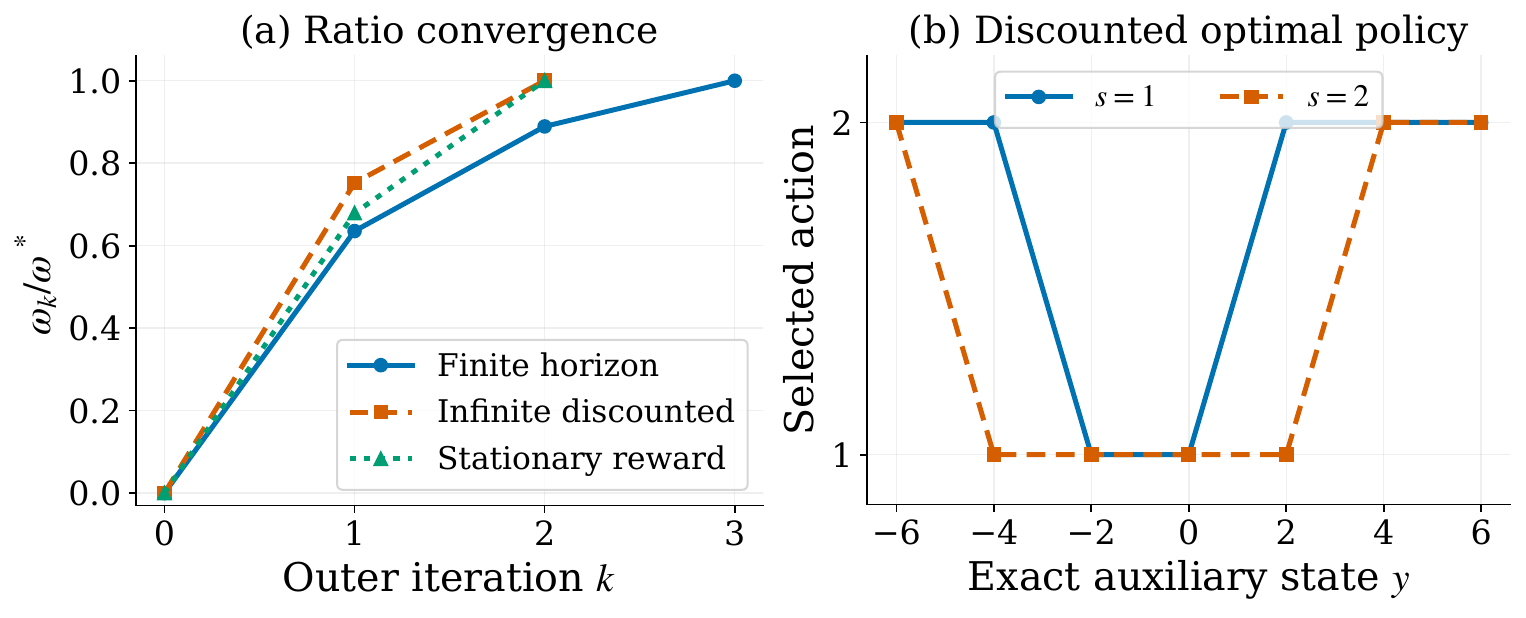}
\caption{(a) Convergence of the outer ratio iteration in three different criteria; (b) The Omega-optimal policy of the infinite-horizon discounted MDP for interior states.}
\label{fig:revised_simple_convergence}
\end{figure}

For independent verification, we enumerate all $2^7=128$ history-dependent deterministic policies in the finite-horizon model, all $2^{14}=16{,}384$ history-dependent interior policies with the sufficient tail continuation in the infinite-horizon discounted model, and all four stationary deterministic policies in the stationary model. Table~\ref{tab:revised_simple_verification} agrees with the respective algorithms' results in all cases, which validates the correctness of our proposed methods. Moreover, the number of outer ratio iterations are also reported in Table~\ref{tab:revised_simple_verification} and Figure~\ref{fig:revised_simple_convergence}(a). We observe that our bilevel optimization method converges only after 2 or 3 outer iterations, because the solutions of the inner parametric MDPs effectively guide the outer ratio iteration. The Omega-optimal policy in the infinite-horizon discounted model is illustrated by Figure~\ref{fig:revised_simple_convergence}(b), which always selects action 2 for other states in both tails. We can see that the optimal action in Figure~\ref{fig:revised_simple_convergence}(b) varies with $y$ even at a fixed physical state $s$, illustrating the need of reward-history information.

\subsection{Inventory management}\label{subsec:inventory}
In this subsection, we apply the Omega ratio MDP optimization to a stylized inventory management problem.
Consider a single-item, lost-sales inventory system with capacity nine, so that the physical state space is exactly $\cS=\{0,1,\ldots,9\}$. At the start of a period, $s$ units are available and the controller orders $a\in\{0,\ldots,9-s\}$. Replenishment is immediate, with no lead time. Independent demand $\xi_t$ is then observed, sales are $\min\{s+a,\xi_t\}$, unmet demand is lost, and the next inventory and one-step reward are
\begin{equation*}
 S_{t+1}=(s+a-\xi_t)^+,\qquad
 R_t=6\min\{s+a,\xi_t\}-2a-(s+a-\xi_t)^+-6(\xi_t-s-a)^+.
\end{equation*}
The selling price is 6, unit procurement cost is 2, holding cost is 1 per remaining unit, and lost-sale cost is 6 per unmet unit. There is no fixed ordering charge, backlog, or terminal salvage value. The distribution of demand $\xi$ is
\begin{center}\small
\begin{tabular}{c|rrrrrrrrrrr}
$\xi$&0&1&2&3&4&5&6&7&8&9&20\\\hline
$\Pp(\xi)$&0.08&0.10&0.16&0.20&0.18&0.12&0.06&0.025&0.015&0.01&0.05
\end{tabular}
\end{center}
The demand $\xi=20$ represents an infrequent shortage shock.
We start at $S_0=5$, use $T=8$ for cumulative rewards and $\gamma=0.5$ for discounting, and set a target of two monetary units per effective period: $\tau_T=16$, $\tau_\gamma=4$, and $\tau_{\rm st}=2$. 

\paragraph{Representation and verification.}
All rewards are integers in $[-120,54]$. Thus the finite lattice is exact, and the discounted interior coordinate is an exact set $\mathcal Y = \{-238,-236,\ldots,238\}$, with $C=240$ and 2,390 augmented interior states. No inventory or reward state is rounded. 
The inventory model satisfies Assumption~\ref{ass:unichain}: every stationary policy is unichain, but it need not make all ten inventory levels recurrent. Indeed, demand 20 sends every state to state~0 with probability $0.05$, so every closed class contains state 0 and the invariant distribution $\bm \pi$ is unique.

\begin{table}[htbp]
\centering\renewcommand{\baselinestretch}{1.0}\small\setlength{\tabcolsep}{4pt}
\caption{Performance comparison of inventory policy outcomes at three different criteria.}
\label{tab:revised_inventory_results}
\begin{tabular}{llrrrrr}
\toprule
Criterion & Policy & $\Omega_\tau$ & $\E[G]$  & $\Pp(G<\tau)$ & $\mathrm{CVaR}_{0.05}$ \\
\midrule
Finite & $\Omega$-optimal & 8.3802 & 46.7667 & 0.1742 & -41.005 \\
 & Mean-optimal & 6.2932 & 52.3562 & 0.2025 & -61.656 \\
 \midrule
Discounted & $\Omega$-optimal & 4.3323 & 15.6878 & 0.1729$^\dagger$ & -47.017$^\dagger$ \\
 & Mean-optimal & 3.8460 & 16.3400 & 0.1547$^\dagger$ & -56.923$^\dagger$ \\
 \midrule
Stationary & $\Omega$-optimal & 1.8199 & 5.7571 & 0.3614 & -37.535 \\
 & Mean-optimal & 1.8021 & 5.8900 & 0.3556 & -42.800 \\
\bottomrule
\end{tabular}
\end{table}

Table~\ref{tab:revised_inventory_results} presents the performance comparison of the Omega-optimal and mean-optimal policies under the three criteria. The finite and discounted optimizations use the exact reward-state representation, so they are not subject to discretization error. The performance comparison includes the Omega ratios, expected returns, below-target probabilities, and CVaR.
Here the CVaR is defined on the left lower tail with confidence level 0.05, i.e., the average of the worst 5$\%$ of rewards, which is given by
\[
 \mathrm{CVaR}_{0.05}(G):=\frac{1}{0.05}\int_0^{0.05}F_G^{-1}(\nu)\,{\rm d}\nu.
\]
The exact finite and stationary probability laws supply the corresponding distribution calculations. For the discounted case, we do not have exact distribution and use Monte Carlo simulation to estimate the below-target probability and CVaR, marked with $\dagger$. The results show that the Omega-optimal policies outperform the mean-optimal policies in terms of Omega ratio and CVaR under all three criteria, with a slightly lower expected return. However, the Omega-optimal policies increase the below-target probabilities in the discounted and stationary cases, which indicates that different risk preferences may not be compatible.

\begin{figure}[htbp]
\centering\renewcommand{\baselinestretch}{1.0}\small
\includegraphics[width=0.95\linewidth]{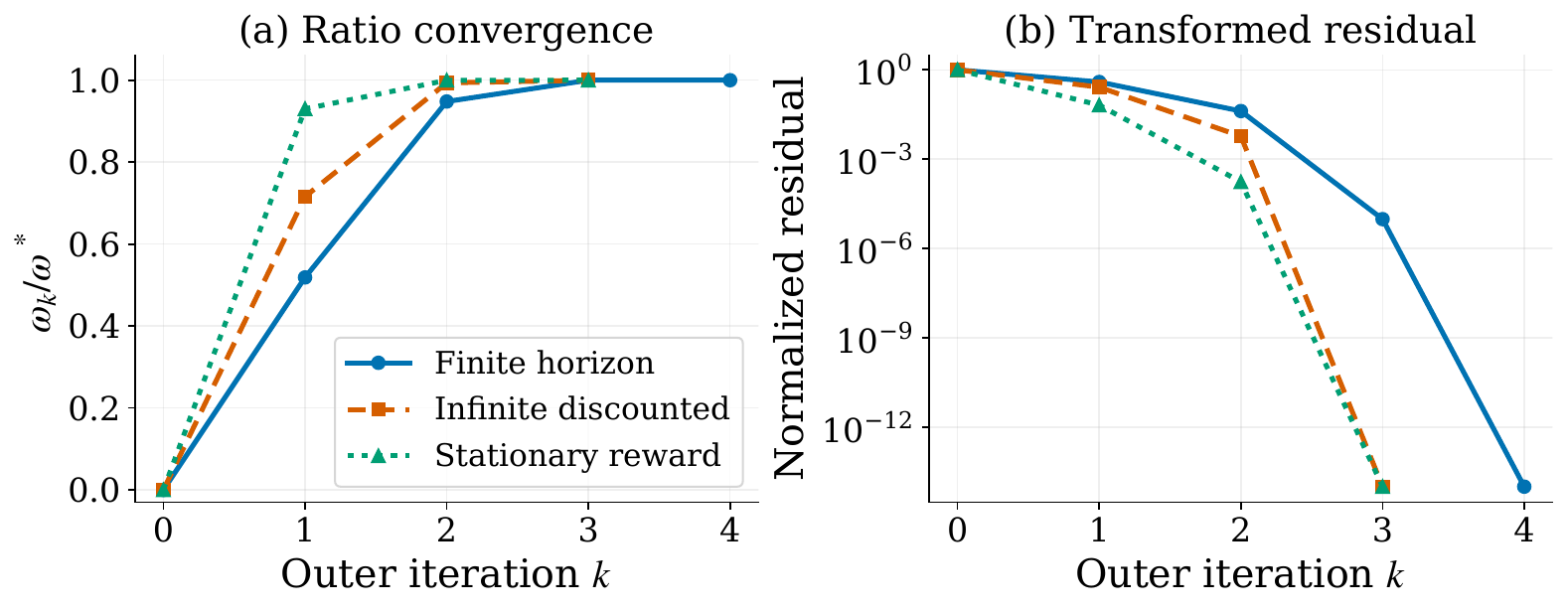}
\caption{Convergence behaviors of the bilevel method for Omega ratio optimization.}
\label{fig:revised_inventory_convergence}
\end{figure}

Figure~\ref{fig:revised_inventory_convergence} illustrates the convergence of the outer ratio iteration and the transformed residuals between $\omega_k$ and $\omega^*$ for the three different criteria. We observe that the Omega ratios are monotonely increasing and converge after only 3 or 4 iterations. The convergence behavior is consistent with the theoretical results in Section~\ref{sec:framework}. It reveals that the bilevel optimization method is efficient.

\begin{figure}[htbp]
\centering\renewcommand{\baselinestretch}{1.0}\small
\includegraphics[width=0.95\linewidth]{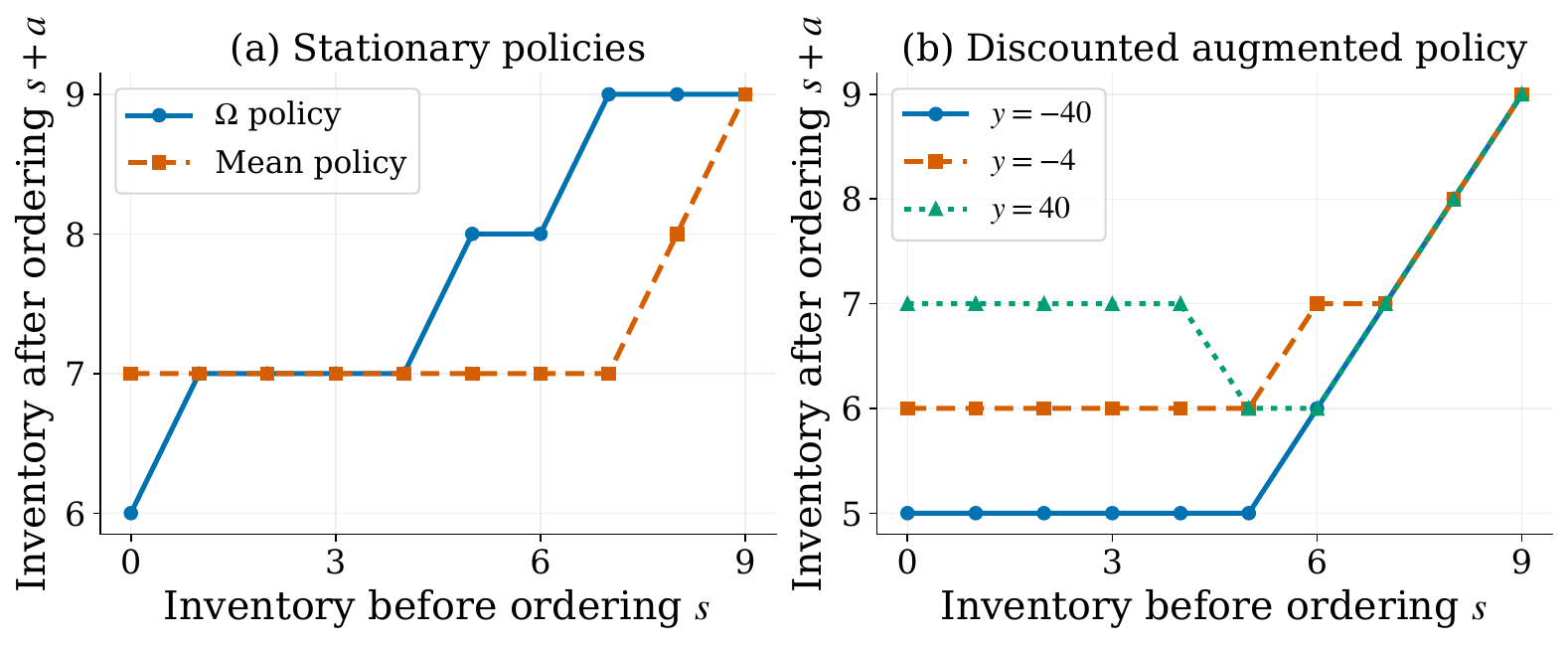}
\caption{Policy behaviors at stationary and discounted infinite MDP models, respectively.}
\label{fig:revised_inventory_policy}
\end{figure}

Figure~\ref{fig:revised_inventory_policy}(a) shows the ordering behavior of the Omega-optimal and mean-optimal policies at the stationary criterion. We can observe that the mean-optimal policy exhibits a threshold structure called a \emph{base-stock policy}, which is consistent with the classical inventory control literature. However, the Omega-optimal policy does not have such structure, but presents a multi-threshold structure.
Figure~\ref{fig:revised_inventory_policy}(b) shows the ordering behavior of the discounted Omega-optimal policy at three different slices of auxiliary state $y$. The dependence on $y$ allows for different ordering decisions at the same physical inventory level, which demonstrates the need of history-dependent policies. Interestingly, when $y=-40$, the ordering behavior also presents a base-stock structure.

\begin{figure}[htbp]
\centering\renewcommand{\baselinestretch}{1.0}\small
\includegraphics[width=0.95\linewidth]{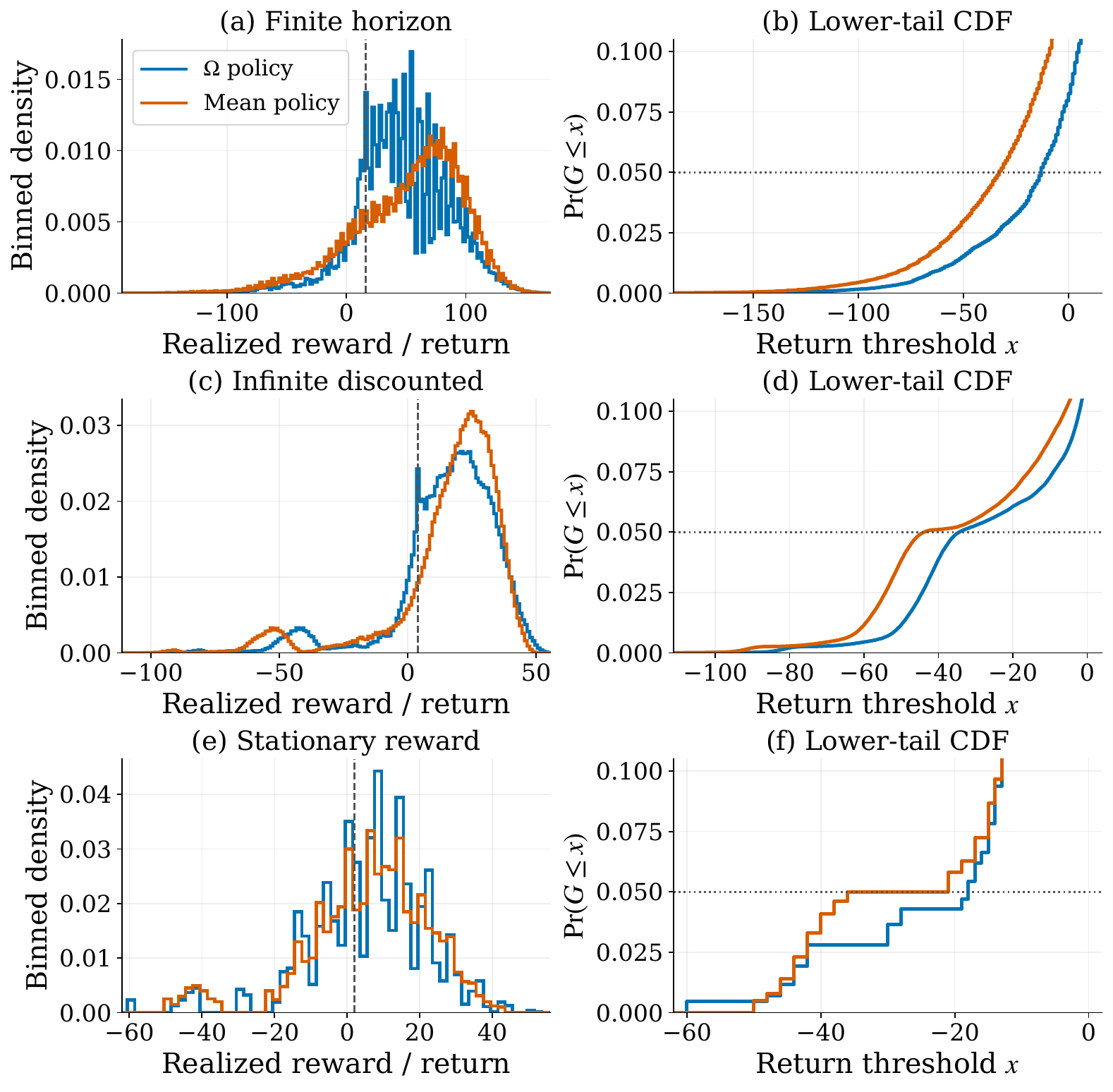}
\caption{Distribution densities with respective targets (vertical dashed lines) and lower-tail CDFs with the worst 5\% (horizontal dashed lines) of inventory returns in different models.}
\label{fig:revised_inventory_distributions}
\end{figure}

Figure~\ref{fig:revised_inventory_distributions} displays the \emph{binned probability densities} and the lower-tail CDF of rewards under Omega-optimal and mean-optimal policies in three different criteria. The plots reveal reduced severe-loss exposure under the optimized policies, while preserving differences near the target and in the right tail. The Omega-optimal policies have smaller expected returns, but they have larger CVaR at left lower tails, which indicates that the Omega ratio optimization can reduce the downside risk.

\section{Conclusion}\label{sec:conclusion}
This paper studies Omega ratio optimization for finite-horizon accumulated rewards, infinite-horizon discounted rewards, and stationary one-period rewards in discrete-time MDPs. The fractional and nonadditive nature of the Omega ratio prevents the direct application of standard dynamic programming. We transform the original Omega ratio MDP into a bilevel optimization reformulation, where the inner problem is a ratio-parametric MDP and the outer problem is a root-finding problem for the optimal ratio. For accumulated rewards in finite-horizon and infinite-horizon discounted models, the inner parametric MDPs are solved on an augmented state space that includes the physical state and accumulated reward in history. For stationary one-period rewards, the inner parametric MDPs are defined on the physical state space with transformed one-step rewards. In particular, the augmented MDP for the infinite-horizon discounted model faces the challenge of unboundedness of the auxiliary state and value functions, and we propose a centered Bellman optimality equation to address this challenge. With such transformations, the inner parametric MDPs retain a standard MDP structure, and the outer ratio optimization presents a strictly monotone structure and is solved by a ratio iteration method. Algorithms are proposed for all three cases of MDP models and the error bound for $\epsilon$-optimal policies is established. The bilevel optimization reformulation connects the original Omega ratio MDP with a sequence of inner parametric MDPs, and numerical experiments illustrate the effectiveness of our optimization methods.

This paper presents a novel bilevel optimization framework for addressing the failure of dynamic programming principle for MDPs with risk and ratio objectives. It is promising to extend this framework to other ratio-based objectives, such as the Sharpe ratio and the Sortino ratio. The proposed bilevel optimization method may also be extended to continuous-time MDPs models. Moreover, the integration with data-driven methods in the regime of reinforcement learning is also an important direction for future research.

\begingroup
\bibliographystyle{apalike}
\bibliography{references}
\endgroup

\end{document}